\documentclass[11pt,twoside,openright]{amsart}
\usepackage[a4paper,top=3cm,bottom=3cm,inner=3cm,outer=2.6cm]{geometry}
\usepackage[T1]{fontenc}
\usepackage[utf8]{inputenc}
\usepackage{lmodern}
\usepackage{amsmath,amssymb,amsthm}
\usepackage{enumerate}
\usepackage{tikz}
\usepackage[colorlinks=true,linkcolor=blue!60!black,citecolor=green!40!black,urlcolor=blue]{hyperref}

\theoremstyle{plain}
\newtheorem{theorem}{Theorem}[section]
\newtheorem{proposition}[theorem]{Proposition}
\newtheorem{lemma}[theorem]{Lemma}
\newtheorem{corollary}[theorem]{Corollary}
\theoremstyle{definition}
\newtheorem{definition}[theorem]{Definition}
\newtheorem{example}[theorem]{Example}
\newtheorem{remark}[theorem]{Remark}
\numberwithin{equation}{section}

\newcommand{\Z}{\mathbb{Z}}
\newcommand{\R}{\mathbb{R}}
\newcommand{\C}{\mathbb{C}}
\newcommand{\K}{\mathbb{K}}
\newcommand{\Hq}{\mathbb{H}}

\newcommand{\Proj}{\mathbb{P}}
\newcommand{\g}{\mathfrak{g}}
\newcommand{\h}{\mathfrak{h}}
\newcommand{\q}{\mathfrak{q}}
\renewcommand{\k}{\mathfrak{k}}
\newcommand{\p}{\mathfrak{p}}
\newcommand{\aaa}{\mathfrak{a}}
\newcommand{\m}{\mathfrak{m}}
\newcommand{\n}{\mathfrak{n}}
\newcommand{\ttt}{\mathfrak{t}}
\newcommand{\bb}{\mathfrak{b}}
\newcommand{\uu}{\mathfrak{u}}
\newcommand{\fl}{\mathfrak{l}}
\newcommand{\fz}{\mathfrak{z}}
\newcommand{\gl}{\mathfrak{gl}}

\newcommand{\so}{\mathfrak{so}}

\newcommand{\cB}{\mathcal{B}}
\newcommand{\cI}{\mathcal{I}}
\newcommand{\cJ}{\mathcal{J}}
\newcommand{\cF}{\mathcal{F}}
\newcommand{\cG}{\mathcal{G}}
\newcommand{\cL}{\mathcal{L}}
\newcommand{\cM}{\mathcal{M}}
\newcommand{\cO}{\mathcal{O}}
\newcommand{\cP}{\mathcal{P}}
\newcommand{\cS}{\mathcal{S}}
\newcommand{\cW}{\mathcal{W}}
\newcommand{\GL}{\mathrm{GL}}
\newcommand{\SL}{\mathrm{SL}}
\newcommand{\SO}{\mathrm{SO}}
\newcommand{\SU}{\mathrm{SU}}
\newcommand{\OO}{\mathrm{O}}
\newcommand{\UU}{\mathrm{U}}
\newcommand{\Sp}{\mathrm{Sp}}
\newcommand{\PD}{\mathrm{PD}}
\newcommand{\Pmin}{P_{\min}}
\newcommand{\Ad}{\mathrm{Ad}}
\newcommand{\ad}{\mathrm{ad}}
\newcommand{\End}{\mathrm{End}}
\newcommand{\Aut}{\mathrm{Aut}}
\newcommand{\Tr}{\mathrm{Tr}}
\newcommand{\Span}{\mathrm{span}}
\newcommand{\Lie}{\mathrm{Lie}}
\newcommand{\spec}{\mathrm{spec}}
\newcommand{\1}{\mathbf{1}}
\renewcommand{\Re}{\mathrm{Re}}

\newcommand{\la}{\langle}
\newcommand{\ra}{\rangle}
\newcommand{\oline}{\overline}
\newcommand{\eps}{\varepsilon}
\newcommand{\subeq}{\subseteq}
\newcommand{\supeq}{\supseteq}

\newcommand{\leBr}{\preceq_{\mathrm{Br}}}
\newcommand{\lSm}{\leftarrow_{\mathrm{Sm}}}
\newcommand{\leSm}{\preceq_{\mathrm{Sm}}}

\begin{document}


\title{Real and Complex Flag Manifolds -- An introduction via projective flows}

\author{Joachim Hilgert}
\address{Institut f\"ur Mathematik, Universit\"at Paderborn, D-33095 Paderborn, Germany}
\email{joachim.hilgert@uni-paderborn.de} 

\begin{abstract}
We give an elementary introduction to real and complex flag manifolds which treats both cases
on the same footing. A flag manifold of a linear reductive group $G$ is defined as the orbit,
in a projective space, of a point fixed by a minimal parabolic subgroup, and every
homogeneous space $G/P$ with $P$ parabolic is shown to arise in this way. Linear flows
$t\mapsto[e^{tX}v]$ on projective spaces are then used as a tool to derive the basic structure
theory: the Bruhat decomposition, the closure relations of Bruhat cells in terms of the
Bruhat--Chevalley order, the Tits system of $G$, and the results of Borel and Tits on the
classification and conjugacy of parabolic subgroups. We also characterize the flag manifolds
among the compact orbits in projective spaces. Lie theoretic facts are quoted from standard
textbooks whenever they are not elementary, and each section ends with notes on the
literature. An outlook relates the material to buildings, real points of algebraic flag
varieties, Morse theory and convexity.
\end{abstract}

\maketitle

\section*{Introduction}

Flag manifolds are the compact homogeneous spaces $G/P$ of reductive groups $G$, where $P$ is
a parabolic subgroup. Spaces of flags of subspaces of $\K^n$, Grassmannians, projective
spaces, spaces of isotropic flags for symplectic, orthogonal or Hermitian forms, and the
boundaries of Riemannian symmetric spaces are examples. Flag manifolds appear in
representation theory, harmonic analysis, algebraic geometry and the theory of discrete
groups.

The standard accounts of their structure are of two kinds. Borel and Tits work with
algebraic groups over arbitrary fields and obtain real flag manifolds as real points of
algebraic flag varieties. Analytic treatments, such as Warner's, handle complex and real
groups with quite different methods. Neither is a convenient entry point for a reader who
wants the basic definitions and the main structural results with complete, short proofs, and
who wants to see real and complex flag manifolds on the same footing.

These notes take a different route. A flag manifold of a linear group $G\subeq\GL(V)$ is
defined as the orbit $G\cdot x_o\subeq\Proj(V)$ of a point $x_o$ fixed by a minimal parabolic
subgroup (Section~\ref{ch:flag}). For the full flag manifold of $\K^n$ this is just the
description of a flag by its Pl\"ucker coordinates. All structural results are then derived
from the behavior of the \emph{linear flows} $t\mapsto[e^{tX}v]$ on $\Proj(V)$ induced by
selfadjoint operators $X$. For suitable $X$ the restriction of this flow to a flag manifold is
a gradient flow with finitely many fixed points. Its stable and unstable manifolds are the
Bruhat cells, and the way orbits connect fixed points encodes the closure relations among the
cells. In this way one obtains, with the same arguments for real and complex groups:
\begin{itemize}
\item the Bruhat decomposition and the dimensions of the Bruhat cells (Section~\ref{ch:bruhat});
\item the closure relations of Bruhat cells in terms of the Bruhat--Chevalley order of the
Weyl group (Sections~\ref{ch:bruhat} and \ref{ch:tits});
\item the Tits system of $G$ and the classification and conjugacy of parabolic subgroups, i.e.\
the results of Borel and Tits for real reductive groups (Section~\ref{ch:tits});
\item a characterization of flag manifolds among the compact orbits in projective spaces
(Section~\ref{ch:flag}).
\end{itemize}
Dynamical systems are not a goal of these notes. Flows are used as a tool, and only very
little of their general theory is needed: everything is reduced to explicit computations
with linear flows and to linearizing charts on flag manifolds.

Lie theory is not a goal either. What can be proved in a short and elementary way is proved;
for the rest we refer to the standard texts  \cite{HN12,Kn02,Wa72,He78}.  Facts about Coxeter groups and Tits systems are quoted from \cite{Hum90} and
\cite{Bou456}.

Each section ends with notes that explain where in the literature, and in which context, the
results of the section can be found. The last section is an outlook. It relates the material
to Tits systems and buildings, to real points of algebraic flag varieties, and to the
dynamics of flows on flag manifolds.

The text grew out of an unpublished manuscript on complex flag manifolds written at the TU
Clausthal in 1997, and out of the paper \cite{Hi26}. The latter is a companion to these notes: it
uses the special flows studied here to determine the attractor--repellor networks of
Robbin and Salamon on real and complex flag manifolds, and it relies on the present text for
the structure theory of flag manifolds.

\subsection*{Declaration on the use of AI}
The author used Claude (Anthropic) in chat mode to assist in extending the  1997 manuscript to real flag manifolds and then extract the concise introduction presented here. The author takes full responsibility for the content of this work.


\section{Flags}\label{ch:flags}

Throughout, $\K$ denotes $\R$ or $\C$. In this section we describe the motivating examples:
spaces of flags of subspaces of $\K^n$, possibly subject to isotropy conditions. They are
homogeneous spaces of linear groups, and they can be realized as orbits in projective spaces.
The last subsection explains which feature of these realizations will serve as the general
definition of a flag manifold.

\subsection{Flags in vector spaces}\label{sec:flags}

\subsubsection{Full flags}\label{ss:fullflags}
Let $V$ be an $n$-dimensional $\K$-vector space. A \emph{flag} in $V$ is a sequence
$(V_1,\ldots,V_n)$ of subspaces with
\[\{0\}\subsetneq V_1\subsetneq V_2\subsetneq\ldots\subsetneq V_n=V,\qquad\dim_\K V_j=j .\]
Let $\cF(V)$ be the set of all flags. A basis $v_1,\ldots,v_n$ of $V$ determines the flag with
$V_j:=\Span\{v_1,\ldots,v_j\}$, and every flag arises in this way. The group $\GL(V)$ acts on
bases and on flags by $g\cdot(V_1,\ldots,V_n):=(gV_1,\ldots,gV_n)$. Since $\GL(V)$ acts
transitively on bases, it acts transitively on $\cF(V)$. For $V=\K^n$ the stabilizer of the
\emph{standard flag} $(\K,\K^2,\ldots,\K^n)$, where $\K^j:=\Span\{e_1,\ldots,e_j\}$, is the group
$B$ of invertible upper triangular matrices. Hence
\[\GL(n,\K)/B\to\cF(\K^n),\qquad gB\mapsto(g\K,g\K^2,\ldots,g\K^n),\]
is a bijection.

\subsubsection{Partial flags}\label{ss:partialflags}
Let $k=(k_1<\ldots<k_m)$ be integers between $1$ and $n-1$. A \emph{$k$-flag} is a sequence
$V_1\subsetneq\ldots\subsetneq V_m$ of subspaces with $\dim V_j=k_j$. The set $\cF_k(V)$ of all
$k$-flags is again a homogeneous space: for $V=\K^n$, the group $\GL(n,\K)$ acts transitively,
and the stabilizer of the standard $k$-flag $(\K^{k_1},\ldots,\K^{k_m})$ is the group $P_k$ of
block upper triangular matrices with diagonal blocks of sizes
$k_1,k_2-k_1,\ldots,n-k_m$. For $k=(j)$ we obtain the \emph{Grassmannian} $\cG(j,V)$ of
$j$-dimensional subspaces; for $j=1$ this is the projective space $\Proj(V)$.

\subsubsection{Isotropic flags}\label{ss:isotropic}
Let $\beta$ be a non-degenerate bilinear or sesquilinear form on $V$ which is symmetric,
skew-symmetric or Hermitian, and let $\Aut(\beta)\subeq\GL(V)$ be its isometry group. A subspace
$E$ is \emph{isotropic} if $\beta$ vanishes on $E\times E$. Flags of isotropic subspaces give
further examples. For instance, if $\beta=\Omega$ is a symplectic form on $V$, $\dim V=2d$, the
\emph{Lagrangian Grassmannian} $\cL(V,\Omega)$ is the set of isotropic subspaces of dimension
$d$. By Witt's theorem (see e.g.\ \cite{Ar57}, Ch.~III), $\Aut(\beta)$ acts transitively on
isotropic subspaces of a given dimension, and more generally on isotropic $k$-flags. So these
spaces are homogeneous spaces of the classical groups $\Sp(V,\Omega)$, $\OO(p,q)$, $\UU(p,q)$.

\subsubsection{Compactness}\label{ss:compactness}
Fix an inner product on $V$. The Gram--Schmidt procedure turns a basis adapted to a flag into
an orthonormal basis adapted to the same flag. Hence already the orthogonal group $\OO(n)$
(for $\K=\R$) or the unitary group $\UU(n)$ (for $\K=\C$) acts transitively on $\cF_k(\K^n)$.
Since these groups are compact, the spaces of flags are compact in their natural topology. In
Section~\ref{ch:flag} this observation reappears as the Iwasawa decomposition $G=KAN$
together with the fact that $AN$ fixes the base point.

\subsection{Manifold structure}\label{sec:manifold}

\subsubsection{Projective space}
Let $\Proj(V)$ be the set of lines in $V$, and write $[v]:=\K v$ for $v\neq0$. After choice of a
basis, points of $\Proj(V)$ are described by homogeneous coordinates $(x_0:\ldots:x_n)$. The
affine pieces $U_i=\{x_i\neq0\}$ with the coordinates
$(x_0:\ldots:x_n)\mapsto x_i^{-1}(x_0,\ldots,\widehat{x_i},\ldots,x_n)$ form an atlas with rational
coordinate changes. So $\Proj(V)$ is a compact real analytic manifold, and a complex manifold
if $\K=\C$. We write $\pi\colon V\setminus\{0\}\to\Proj(V)$ for the projection.

\subsubsection{Charts on spaces of full flags}\label{ss:fullflagchart}
Let $\bar N\subeq\GL(n,\K)$ be the group of lower triangular unipotent matrices. The
multiplication map $\bar N\times B\to\GL(n,\K)$ has bijective differential at $(\1,\1)$,
because strictly lower and upper triangular matrices span $\gl(n,\K)$, and $\bar N\cap B=\{\1\}$.
So $\bar N\to\cF(\K^n)$, $g\mapsto g\cdot(\K,\ldots,\K^n)$, is injective and a homeomorphism from a
neighborhood of $\1$ onto a neighborhood of the standard flag. Translating with $\GL(n,\K)$
gives an atlas with analytic coordinate changes. In fact $\bar N\cdot(\K,\ldots,\K^n)$ is open and
dense in $\cF(\K^n)$; this is the simplest instance of the \emph{big cell} of the Bruhat
decomposition (Section~\ref{ch:bruhat}). The same construction works for every homogeneous
space of a linear Lie group by a closed subgroup (\S\ref{ss:homogeneous}).

\subsection{Projective realizations}\label{sec:plucker}

\subsubsection{Orbits in projective spaces}
Let $\rho\colon G\to\GL(V)$ be a representation of a group $G$. Then $G$ acts on $\Proj(V)$ by
$g\cdot[v]:=[\rho(g)v]$. For $x\in\Proj(V)$ with stabilizer $G_x$ the orbit map
$G/G_x\to\Proj(V)$, $gG_x\mapsto g\cdot x$, is injective. Many homogeneous spaces of interest
arise in this way.

\subsubsection{Pl\"ucker embedding}\label{ss:plucker}
Let $G=\GL(n,\K)$ act on $\bigwedge^j\K^n$ by $g(w_1\wedge\ldots\wedge w_j)=gw_1\wedge\ldots\wedge gw_j$, and
let $x:=[e_1\wedge\ldots\wedge e_j]$. Two non-zero decomposable $j$-vectors
$w_1\wedge\ldots\wedge w_j$ and $w'_1\wedge\ldots\wedge w'_j$ are proportional iff
$\Span\{w_i\}=\Span\{w'_i\}$. Hence $G_x=P_{(j)}$, and
\[\cG(j,\K^n)\to\Proj\big(\textstyle\bigwedge^j\K^n\big),\qquad
\Span\{w_1,\ldots,w_j\}\mapsto[w_1\wedge\ldots\wedge w_j],\]
is injective. This is the \emph{Pl\"ucker embedding}. The homogeneous coordinates of the image
with respect to the basis $e_{i_1}\wedge\ldots\wedge e_{i_j}$, $i_1<\ldots<i_j$, are the
\emph{Pl\"ucker coordinates}. The image is the set of lines spanned by decomposable vectors.
It is the zero set of homogeneous polynomials, the Pl\"ucker relations, by the following
lemma.

\begin{lemma}\label{lem:pure}
Let $0\neq u\in\bigwedge^j\K^n$ with $1\le j<n$, and $T_u(v):=u\wedge v$ for $v\in\K^n$. Then
$\dim\ker T_u\le j$, with equality iff $u$ is decomposable.
\end{lemma}

\begin{proof}
Extend a basis $v_1,\ldots,v_k$ of $\ker T_u$ to a basis $v_1,\ldots,v_n$ of $\K^n$ and write
$u:=\sum_Ic_Iv_I$ with $v_I:=v_{i_1}\wedge\ldots\wedge v_{i_j}$. For $i\le k$, $0=u\wedge v_i=\sum_{i\notin
I}c_I\,v_I\wedge v_i$, and the $v_I\wedge v_i$ with $i\notin I$ are linearly independent. So $c_I\neq0$
implies $\{1,\ldots,k\}\subeq I$, whence $k\le j$, and $k=j$ forces $u=c\,v_1\wedge\ldots\wedge v_j$.
Conversely, if $u=w_1\wedge\ldots\wedge w_j\neq0$, then $w_1,\ldots,w_j\in\ker T_u$ are independent.
\end{proof}

The condition $\dim\ker T_u=j$ means that all minors of size $n-j+1$ of the matrix of $T_u$
vanish, and these minors are homogeneous polynomials in $u$.

\subsubsection{Partial flags}\label{ss:segre}
For $k=(k_1,\ldots,k_m)$ let $G=\GL(n,\K)$ act on
$V_k:=\bigwedge^{k_1}\K^n\otimes\ldots\otimes\bigwedge^{k_m}\K^n$ and put
$x_k:=[(e_1\wedge\ldots\wedge e_{k_1})\otimes\ldots\otimes(e_1\wedge\ldots\wedge e_{k_m})]$. Non-zero pure tensors
are proportional iff their factors are, so $G_{x_k}=P_{(k_1)}\cap\ldots\cap P_{(k_m)}=P_k$, and
$\cF_k(\K^n)\to\Proj(V_k)$, $(V_1,\ldots,V_m)\mapsto g\cdot x_k$ for $V_j=g\K^{k_j}$, is injective.

\subsection{What is a flag manifold?}\label{sec:whatis}

\subsubsection{The common feature}\label{ss:common}
In all examples above, the base point $x$ in projective space has the following property. Let
$A$ be the group of diagonal matrices with positive entries, $N$ the group of upper triangular
unipotent matrices, and $M$ the group of diagonal matrices with entries of absolute value
one. Then $MAN=B$ fixes $x$, because $B$ preserves the standard flag. Moreover:
\begin{enumerate}
\item[(a)] the vector spanning $x$ is an eigenvector for all of $A$, i.e.\ a \emph{weight vector},
and it is annihilated by the Lie algebra of $N$, i.e.\ it is a \emph{highest weight vector};
\item[(b)] the orbit is compact, and already the compact group $\UU(n)$ or $\OO(n)$ acts
transitively;
\item[(c)] $A$ has only finitely many fixed points on the orbit, namely the coordinate flags
$(\K e_{\sigma(1)},\K e_{\sigma(1)}+\K e_{\sigma(2)},\ldots)$, $\sigma$ a permutation.
\end{enumerate}
For general linear groups $G$ there are analogs $K$, $A$, $N$, $M$ of these groups, coming from
the Cartan and Iwasawa decompositions (Section~\ref{ch:lie}). We shall \emph{define} a flag
manifold of $G$ to be an orbit $G\cdot x_o$ in some $\Proj(V)$ of a point $x_o$ fixed by the
minimal parabolic subgroup $\Pmin:=MAN$ (Definition~\ref{def:flag}). Such points are
called \emph{highest weight points}. A parabolic subgroup of $G$ is then the stabilizer of a point
in a flag manifold.

\subsubsection{Why not just compact orbits?}\label{ss:whynot}
For complex groups one can define flag manifolds as the compact orbits in projective spaces.
For real groups this does not work. The compact group $T=\SO(2)$ acts transitively on
$\Proj(\R^2)$, but $\Proj(\R^2)$ should not count as a flag manifold of $T$: for compact $G$ the
only flag manifold is a point. In this example $A$ is trivial, and property (c) fails, since
all points of the orbit are $A$-fixed. We shall see in \S\ref{sec:compactorbits} that this is
the only thing that can go wrong: a compact $G$-orbit in $\Proj(V)$ is a flag manifold iff $A$
has only finitely many fixed points on it. In dynamical terms: iff the flows $[e^{tX}v]$ with
generic $X$ in the Lie algebra of $A$ have isolated fixed points on it.

\subsection{Notes on Section~\ref{ch:flags}}
Grassmannians are named after H.~Gra{\ss}mann, whose \emph{Ausdehnungslehre} (1844) introduced
exterior algebra, and Pl\"ucker coordinates after J.~Pl\"ucker, who introduced them for lines
in three-space. The algebraic geometry of Grassmannians and flag varieties is treated in
\cite{Harris} and \cite{FH91}; the description of flag manifolds as orbits of highest weight
vectors is classical in the representation theory of complex groups (\cite{FH91}, Lecture~23).
Witt's theorem is proved in \cite{Ar57}, Ch.~III. The idea of describing flag manifolds as
orbits of highest weight points also for real groups was first used in \cite{Hi26}.
\section{Linear flows on projective spaces}\label{ch:flows}

In this section $V$ is a finite-dimensional $\K$-vector space with an inner product
$\la\cdot\mid\cdot\ra$, and $X\in\End_\K(V)$ is \emph{selfadjoint}. The one-parameter group
$e^{tX}$ acts on $\Proj(V)$ by
\[\Phi_X(t,[v]):=e^{tX}\cdot[v]:=[e^{tX}v].\]
We call $\Phi_X$ a \emph{linear flow}. Everything we need about linear flows on projective spaces is
contained in this section. All proofs are explicit computations.

\subsection{Limits and fixed points}\label{sec:limits}

\subsubsection{Eigenspace decomposition}
Let $\spec(X)\subeq\R$ be the spectrum of $X$ and $V_\nu:=\ker(X-\nu\1)$. Then
$V=\bigoplus_{\nu\in\spec(X)}V_\nu$ is an orthogonal decomposition, and $e^{tX}$ acts on $V_\nu$ by
$e^{t\nu}$. A point $[v]$ is fixed by all $e^{tX}$ iff $v$ is an eigenvector. So the fixed point
set of $\Phi_X$ is the disjoint union
\[\Proj(V)^X=\bigcup_{\nu\in\spec(X)}\Proj(V_\nu).\]
For $v=\sum_\nu v_\nu$ with $v_\nu\in V_\nu$ let $\nu_+(v)$ and $\nu_-(v)$ be the largest and the
smallest $\nu$ with $v_\nu\neq0$.

\begin{proposition}\label{prop:limits}
For every $x=[v]\in\Proj(V)$ the limits $\lim_{t\to\pm\infty}e^{tX}\cdot x$ exist, and
\[\lim_{t\to\infty}e^{tX}\cdot x=[v_{\nu_+(v)}],\qquad\lim_{t\to-\infty}e^{tX}\cdot x=[v_{\nu_-(v)}].\]
\end{proposition}

\begin{proof}
$e^{-t\nu_+}e^{tX}v=v_{\nu_+}+\sum_{\nu<\nu_+}e^{t(\nu-\nu_+)}v_\nu\to v_{\nu_+}$ for $t\to\infty$, with
$\nu_+=\nu_+(v)$. The case $t\to-\infty$ is analogous.
\end{proof}

\subsubsection{Stable and unstable sets}\label{ss:stableprojective}
For a fixed point $x$ let
\[\cW^s(x):=\{y\mid\lim_{t\to\infty}e^{tX}\cdot y=x\},\qquad
\cW^u(x):=\{y\mid\lim_{t\to-\infty}e^{tX}\cdot y=x\}\]
be its \emph{stable} and \emph{unstable set}. Proposition~\ref{prop:limits} gives:

\begin{corollary}\label{cor:projstable}
For $x=[v_\nu]\in\Proj(V_\nu)$,
\[\cW^s(x)=\pi\Big(v_\nu+\bigoplus_{\mu<\nu}V_\mu\Big),\qquad
\cW^u(x)=\pi\Big(v_\nu+\bigoplus_{\mu>\nu}V_\mu\Big).\]
In particular these sets are cells, i.e.\ diffeomorphic to vector spaces.
\end{corollary}

\subsubsection{Rotations}\label{ss:rotations}
Selfadjointness is essential. The rotation flow $e^{tJ}$ with
$J=\left(\begin{smallmatrix}0&1\\-1&0\end{smallmatrix}\right)$ has no fixed points on
$\Proj(\R^2)$. On $\Proj(\C^2)$ it has the two fixed points $(1:\pm i)$, the eigenlines of $J$.
For complex $V$ every linear flow has fixed points, since every operator has eigenvectors.
For real $V$ this is false. This simple fact is the root of the differences between real and
complex flag manifolds discussed in \S\ref{sec:compactorbits}.

\subsection{Gradient structure}\label{sec:gradient}

\subsubsection{Fubini--Study metric}
$\Proj(V)$ carries the \emph{Fubini--Study metric}, characterized by
\[\Re\la d\pi_v(u)\mid d\pi_v(w)\ra_{FS}=\frac{\Re\la u\mid w\ra}{\la v\mid v\ra}\qquad\text{for }u,w\perp v .\]
For $\K=\R$ it is the quotient of the round metric on the unit sphere by $\pm1$.

\begin{proposition}\label{prop:gradient}
Let $f_X([v]):=-\frac12\frac{\la Xv\mid v\ra}{\la v\mid v\ra}$. The vector field of $\Phi_X$ is
$-\nabla f_X$, where the gradient is taken with respect to the real part of the Fubini--Study
metric. In particular, $f_X$ is strictly decreasing along non-constant orbits of $\Phi_X$. If
$\cM\subeq\Proj(V)$ is a closed $e^{\R X}$-invariant submanifold, the same holds for $f_X|_\cM$ and
the induced metric.
\end{proposition}

\begin{proof}
Differentiating $f_X\circ\pi$ at $v$ in direction $w$ gives
$-\Re\la u\mid w\ra/\la v\mid v\ra$ with $u:=Xv-\frac{\la Xv\mid v\ra}{\la v\mid v\ra}v\perp v$. By the
definition of the metric, $\nabla f_X([v])=-d\pi_v(u)=-d\pi_v(Xv)$, since $\K v=\ker d\pi_v$. The
velocity of $t\mapsto[e^{tX}v]$ at $t=0$ is $d\pi_v(Xv)$. On a closed invariant submanifold the
flow is tangent to $\cM$, so its vector field is minus the gradient of the restriction.
\end{proof}

\subsection{A fixed point lemma}\label{sec:fixedpointlemma}

The following lemma is the dynamical substitute for the fixed point theorems of Lie and
Borel. It will produce highest weight points in compact orbits.

\begin{lemma}\label{lem:fixedpoint}
Let $\n\subeq\End_\K(V)$ be a set of operators such that $Y(V_\nu)\subeq\bigoplus_{\mu>\nu}V_\mu$ for all
$Y\in\n$ and all $\nu\in\spec(X)$. Let $C\subeq\Proj(V)$ be a non-empty closed set which is
invariant under all $e^{tX}$, $t\in\R$, and all $e^{sY}$, $s\in\R$, $Y\in\n$. Then $C$ contains a
point $[v]$ such that $v$ is an eigenvector of $X$ and $Yv=0$ for all $Y\in\n$.
\end{lemma}

\begin{proof}
Let $\nu$ be maximal among the eigenvalues $\mu$ for which some $[w]\in C$ has $w_\mu\neq0$, and
choose such $[w]$ with $w_\nu\neq0$. Then $\nu_+(w)=\nu$, so $y:=[w_\nu]=\lim_{t\to\infty}e^{tX}\cdot[w]$
lies in $C$ by Proposition~\ref{prop:limits}. Put $v:=w_\nu$. For $Y\in\n$ and $s\in\R$ we have
$e^{sY}\cdot y\in C$ and
\[e^{sY}v-v=\sum_{k\ge1}\frac{s^k}{k!}Y^kv\in\bigoplus_{\mu>\nu}V_\mu .\]
By the choice of $\nu$, no point of $C$ has components in $V_\mu$ with $\mu>\nu$. Hence
$e^{sY}v=v$ for all $s$, and differentiation at $s=0$ gives $Yv=0$.
\end{proof}

The operators $Y$ in the lemma are nilpotent, since they strictly raise eigenvalues of $X$.

\subsection{Notes on Section~\ref{ch:flows}}
The gradient property of linear flows for the Fubini--Study metric is classical. It plays a
central role in the convexity theorems for moment maps of Atiyah \cite{At82} and Guillemin and
Sternberg \cite{GS82}, where the height functions $f_X$ appear as components of the moment map
of a torus action. Flows on flag manifolds generated by elements of a Cartan subspace were
studied systematically by Duistermaat, Kolk and Varadarajan \cite{DKV83}, and in the context of
control theory by Colonius, Kliemann and San Martin; see \cite{BBSM07} and the references there.
Lemma~\ref{lem:fixedpoint} is a version, adapted to our needs, of the Lie--Kolchin and Borel
fixed point theorems (\cite{Hu75}, \S17.6 and \S21.2). In contrast to these, it requires no
solvable group, only a flow which pushes towards the top eigenvalue, together with nilpotent
operators raising eigenvalues.
\section{Linear groups with a Cartan involution}\label{ch:lie}

This section collects the Lie theory needed later. We work with closed subgroups of $\GL(V)$
that are invariant under the adjoint involution with respect to an inner product. For such
groups the Cartan and Iwasawa decompositions and the restricted root decomposition can be
obtained by linear algebra, and we give short proofs. Results that require more of the
general theory are quoted.

Throughout, $V$ is a finite-dimensional $\K$-vector space with an inner product
$\la\cdot\mid\cdot\ra$, and $X^*$ denotes the adjoint of $X\in\End_\K(V)$.

\subsection{Linear Lie groups}\label{sec:linear}

\subsubsection{The Lie algebra of a closed subgroup}\label{ss:liealgebra}
Let $G\subeq\GL(V)$ be a closed subgroup. Then
\[\g:=\{X\in\End_\K(V)\mid e^{tX}\in G\text{ for all }t\in\R\}\]
is a real Lie subalgebra of $\gl(V):=\End_\K(V)$ with respect to $[X,Y]=XY-YX$. The group $G$ is
a submanifold of $\GL(V)$, hence a Lie group, $\exp$ maps a neighborhood of $0$ in $\g$
diffeomorphically onto a neighborhood of $\1$ in $G$, and the identity component $G_o$ is
generated by $\exp\g$ (\cite{HN12}, \S\S4.1, 9.3). For closed subgroups $G_1,G_2$ we have
$\Lie(G_1\cap G_2)=\Lie(G_1)\cap\Lie(G_2)$. We write $\Ad(g)X=gXg^{-1}$ and $\ad(X)Y=[X,Y]$. Then
\begin{equation}\label{eq:conj}
g\exp(X)g^{-1}=\exp(\Ad(g)X),\qquad \Ad(\exp X)=e^{\ad X}
\end{equation}
(\cite{HN12}, Ch.~3 and \S4.1).

\subsubsection{Homogeneous spaces and orbits}\label{ss:homogeneous}
For a closed subgroup $H\subeq G$ the coset space $G/H$ carries a unique manifold structure for
which $G\to G/H$ is a submersion, and $G$ acts smoothly on $G/H$ (\cite{HN12}, \S10.1). If $G$
acts smoothly on a manifold $\cM$ and $x\in\cM$, the stabilizer $G_x$ is closed, and the orbit
map $G/G_x\to\cM$ is an injective immersion; if $G/G_x$ is compact, it is an embedding onto a
closed submanifold. For the action of $G\subeq\GL(V)$ on $\Proj(V)$ and $x=[v]$, the Lie algebra of
$G_x$ is
\[\g_x:=\{Y\in\g\mid Yv\in\K v\},\]
and $T_x(G\cdot x)\cong\g/\g_x$ via $Y\mapsto\frac{d}{dt}\big|_{t=0}e^{tY}\cdot x$.

\begin{lemma}[Product charts]\label{lem:productchart}
Let $\g=\uu_1\oplus\ldots\oplus\uu_k$ be a decomposition into vector subspaces. Then
$(Y_1,\ldots,Y_k)\mapsto\exp(Y_1)\cdots\exp(Y_k)$ maps a neighborhood of $0$ diffeomorphically onto a
neighborhood of $\1$ in $G$. If $\uu\subeq\g$ is a complement of $\g_x$, then $Y\mapsto\exp(Y)\cdot x$
maps a neighborhood of $0$ in $\uu$ diffeomorphically onto a neighborhood of $x$ in $G\cdot x$.
\end{lemma}

\begin{proof}
The differential at $0$ of the first map is $(Y_1,\ldots,Y_k)\mapsto Y_1+\ldots+Y_k$, which is
bijective; apply the inverse function theorem. For the second claim, use the first one with
$\g=\uu\oplus\g_x$ and the fact that $\exp(Y)\exp(Z)\cdot x=\exp(Y)\cdot x$ for $Z\in\g_x$ close to $0$,
together with the description of the manifold structure of $G/G_x$.
\end{proof}

\subsection{Cartan decompositions}\label{sec:cartan}

\subsubsection{Cartan involutions}
The maps
\[\theta(X):=-X^*\quad(X\in\gl(V)),\qquad\vartheta(g):=(g^*)^{-1}\quad(g\in\GL(V)),\]
are involutive automorphisms of $\gl(V)$ and $\GL(V)$, the \emph{Cartan involutions}, and
$\exp\circ\,\theta=\vartheta\circ\exp$. The fixed point group of $\vartheta$ is the unitary group
$\UU(V)$ (the orthogonal group if $\K=\R$), with Lie algebra $\uu(V):=\{X\mid X^*=-X\}$. Let
$\p(V):=\{X\mid X^*=X\}$ and $\PD(V):=\exp\p(V)$, the positive definite operators. By the spectral
theorem, $\exp\colon\p(V)\to\PD(V)$ is a diffeomorphism.

\begin{lemma}[Polar decomposition]\label{lem:polar}
The map $\UU(V)\times\p(V)\to\GL(V)$, $(u,X)\mapsto u\exp X$, is a diffeomorphism.
\end{lemma}

\begin{proof}
For $g\in\GL(V)$ let $X:=\frac12\log(g^*g)\in\p(V)$ and $u:=g\exp(-X)$. Then $u^*u=\1$, so
$g=u\exp X$. If $u\exp X=u'\exp X'$, then $\exp(2X)=g^*g=\exp(2X')$, so $X=X'$ and $u=u'$. The inverse
map $g\mapsto(g\exp(-\frac12\log(g^*g)),\frac12\log(g^*g))$ is smooth.
\end{proof}

\subsubsection{$\vartheta$-invariant groups}\label{ss:standing}
\emph{From now on, $G\subeq\GL(V)$ is a closed connected subgroup with $\vartheta(G)=G$.} We call such
groups \emph{$\vartheta$-invariant linear groups}. Then $\theta\g=\g$, and
\[\g=\k\oplus\p,\qquad\k:=\g\cap\uu(V),\quad\p:=\g\cap\p(V),\]
with $[\k,\k]\subeq\k$, $[\k,\p]\subeq\p$, $[\p,\p]\subeq\k$. Put $K:=G\cap\UU(V)$.

\begin{theorem}[Cartan decomposition]\label{thm:cartan}
$K$ is a compact subgroup with Lie algebra $\k$, and $K\times\p\to G$, $(k,X)\mapsto k\exp X$, is a
diffeomorphism. In particular $K$ is connected.
\end{theorem}

\begin{proof}
$K$ is closed in the compact group $\UU(V)$, and $\Lie(K)=\g\cap\uu(V)=\k$. The map is the
restriction of the diffeomorphism of Lemma~\ref{lem:polar} to the closed submanifold
$K\times\p$, so it is an injective immersion with closed image contained in $G$. Since $\dim
K+\dim\p=\dim G$, the image is open in $G$. As $G$ is connected, the map is onto. Since
$G\cong K\times\p$, $K$ is connected.
\end{proof}

All classical groups $\SL(n,\K)$, $\SO(p,q)_o$, $\SU(p,q)$, $\Sp(2n,\R)$, $\Sp(p,q)$, \dots, with
their standard realizations, are $\vartheta$-invariant linear groups. The Lie algebra $\g$ is
reductive: the orthogonal complement of a $\theta$-invariant ideal is a $\theta$-invariant ideal.
In the terminology of \cite{HN12}, \S16.1, $G$ is a linearly real reductive group. Every
connected real reductive group in the sense of \cite{Kn02}, \S VII.2, has a $\vartheta$-invariant
linear image $\Ad(G)$, and its flag manifolds are those of $\Ad(G)$
(Remark~\ref{rem:nonlinear}).

\subsection{Restricted roots}\label{sec:roots}

\subsubsection{Cartan subspaces and weights}\label{ss:weights}
On $\gl(V)$ we use the real inner product $\la X,Y\ra:=\Re\Tr(XY^*)$. One checks
\begin{equation}\label{eq:adadjoint}
\ad(X)^*=\ad(X^*),
\end{equation}
so $\ad X$ is selfadjoint for $X\in\p$ and skew-adjoint for $X\in\k$. A maximal abelian subspace
$\aaa$ of $\p$ is called a \emph{Cartan subspace}. Its elements are commuting selfadjoint
operators, so
\[V=\bigoplus_{\mu\in\cP}V^\mu,\qquad V^\mu=\{v\in V\mid \forall H\in\aaa:\  Hv=\mu(H)v\},\]
orthogonally, for a finite set $\cP=\cP(\aaa,V)\subeq\aaa^*$ of \emph{weights}. In the same way
\[\g=\g^0\oplus\bigoplus_{\alpha\in\Delta}\g^\alpha,\qquad\g^\alpha=\{Y\in\g\mid \forall H\in\aaa:\ [H,Y]=\alpha(H)Y \},\]
where $\Delta=\Delta(\g,\aaa)\subeq\aaa^*\setminus\{0\}$ is the set of \emph{restricted roots}, and
$m_\alpha:=\dim_\R\g^\alpha$ is the \emph{multiplicity} of $\alpha$. Since $\theta$ fixes $\g^0$ and
$\aaa$ is maximal abelian in $\p$, we have $\g^0=\m\oplus\aaa$ with $\m:=\{Y\in\k\mid[Y,\aaa]=0\}$.
Moreover $\theta\g^\alpha=\g^{-\alpha}$, so $\Delta=-\Delta$ and $m_{-\alpha}=m_\alpha$. The inner product of $\g$
restricted to $\aaa$ induces an inner product $\la\cdot,\cdot\ra$ on $\aaa^*$, and we let
$H_\alpha\in\aaa$ be defined by $\la H_\alpha,H\ra=\alpha(H)$.

\begin{proposition}\label{prop:weightshift}
For $\alpha,\beta\in\Delta\cup\{0\}$ and $\mu\in\cP$ we have $\g^\alpha V^\mu\subeq V^{\mu+\alpha}$ and
$[\g^\alpha,\g^\beta]\subeq\g^{\alpha+\beta}$, with the convention that $V^\nu=0$ for $\nu\notin\cP$ and
$\g^\gamma=0$ for $\gamma\notin\Delta\cup\{0\}$. For $\alpha\in\Delta$ and $Y\in\g^\alpha$ we have
$[Y,\theta Y]=-\|Y\|^2H_\alpha$.
\end{proposition}

\begin{proof}
For $H\in\aaa$, $Y\in\g^\alpha$ and $v\in V^\mu$, $HYv=YHv+[H,Y]v=(\mu+\alpha)(H)Yv$; the bracket
relation follows from the Jacobi identity in the same way. For the last claim,
$[Y,\theta Y]\in\g^0$ and $\theta[Y,\theta Y]=-[Y,\theta Y]$, so $[Y,\theta Y]\in\aaa$. For $H\in\aaa$,
(\ref{eq:adadjoint}) and $Y^*=-\theta Y$ give
$\la[Y,\theta Y],H\ra=\la\theta Y,[Y^*,H]\ra=\la\theta Y,[H,\theta Y]\ra=-\alpha(H)\|Y\|^2$.
\end{proof}

\subsubsection{Positive systems}\label{ss:positive}
Choose $X_o\in\aaa$ with $\alpha(X_o)\neq0$ for $\alpha\in\Delta$ and $\mu(X_o)\neq\nu(X_o)$ for $\mu\neq\nu$ in
$\cP$. Put $\Delta^\pm:=\{\alpha\in\Delta\mid\pm\alpha(X_o)>0\}$ and
\[\n:=\bigoplus_{\alpha\in\Delta^+}\g^\alpha,\qquad\bar\n:=\theta\n=\bigoplus_{\alpha\in\Delta^+}\g^{-\alpha},
\qquad\g=\bar\n\oplus\m\oplus\aaa\oplus\n .\]
By Proposition~\ref{prop:weightshift}, $\n$ and $\aaa\oplus\n$ are subalgebras, and every $Y\in\n$
maps $V^\mu$ into the sum of weight spaces $V^\nu$ with $\nu(X_o)>\mu(X_o)$. So $\n$ satisfies the
hypothesis of Lemma~\ref{lem:fixedpoint} with respect to $X_o$, and its elements are
nilpotent. Let $\Sigma\subeq\Delta^+$ be the set of \emph{simple roots}, the positive roots which
are not sums of two positive roots.

\subsubsection{Examples}\label{ss:examples}
(a) $G=\SL(n,\K)$ with the standard inner product on $\K^n$. Here $\p$ consists of the
Hermitian (symmetric if $\K=\R$) traceless matrices, and we take $\aaa$ to be the real traceless
diagonal matrices. Let $\eps_j(H)$ be the $j$-th diagonal entry. The weights on $\K^n$ are the
$\eps_j$, the restricted roots are the $\eps_j-\eps_k$, $j\neq k$, with multiplicity $1$ if $\K=\R$ and
$2$ if $\K=\C$. For $\Delta^+=\{\eps_j-\eps_k\mid j<k\}$, the algebra $\n$ consists of strictly upper
triangular matrices, $\Sigma=\{\alpha_j=\eps_j-\eps_{j+1}\mid 1\le j<n\}$, and $\m=0$ for $\K=\R$, $\m=i\aaa$ for
$\K=\C$.

(b) The complex case. Suppose $\K=\C$ and $\g$ is a complex subspace of $\gl(V)$. Then $\p=i\k$,
hence $\m=\fz_\k(\aaa)=i\fz_\p(\aaa)=i\aaa$, and $\h:=\aaa\oplus i\aaa$ is a Cartan subalgebra of the
complex reductive Lie algebra $\g$. The restricted roots are the restrictions to $\aaa$ of the
roots of $(\g,\h)$, which are real on $\aaa$. Each complex root space is one-dimensional
(\cite{HN12}, \S6.3), so all $m_\alpha=2$. In particular $\m\oplus\aaa\oplus\n$ is a Borel subalgebra of
$\g$.

(c) $G=\SO(n,1)_o$, the identity component of the isometry group of the form
$\beta(x,x'):=x_1x_1'+\ldots+x_nx_n'-x_{n+1}x_{n+1}'$ on $\R^{n+1}$, $n\ge2$. Here $K=\SO(n)$ acts on
the first $n$ coordinates, and $\aaa=\R H$ with $He_n=e_{n+1}$, $He_{n+1}=e_n$, $He_i=0$ for $i<n$. With
$f_\pm=e_n\pm e_{n+1}$ we have $Hf_\pm=\pm f_\pm$. The restricted roots are $\pm\alpha$ with $\alpha(H)=1$
and $m_\alpha=n-1$, and $\m=\so(n-1)$ acts on $e_1,\ldots,e_{n-1}$.

\subsection{The Iwasawa decomposition}\label{sec:iwasawa}

\subsubsection{A triangular basis}\label{ss:triangular}
Choose an orthonormal basis of $V$ consisting of weight vectors, ordered by decreasing values
$\mu(X_o)$. In this basis, elements of $\n$ are strictly upper triangular, elements of $\aaa$ are
real diagonal, elements of $\m$ are block diagonal and skew-Hermitian, and elements of $\bar\n$
are strictly lower triangular.

\begin{lemma}\label{lem:triang}
\begin{enumerate}
\item[{\rm(i)}] The elements of $\g$ which are strictly upper triangular in this basis are exactly
the elements of $\n$.
\item[{\rm(ii)}] $\g=\k\oplus\aaa\oplus\n$ (\emph{Iwasawa decomposition} of $\g$).
\end{enumerate}
\end{lemma}

\begin{proof}
(i) Write $Z=Z_-+Z_0+Z_+$ with $Z_-\in\bar\n$, $Z_0\in\m\oplus\aaa$, $Z_+\in\n$. If $Z$ is strictly upper
triangular, then $Z_-=0$ (it is the part below the diagonal blocks), and $Z_0$ is strictly
upper triangular and block diagonal with blocks of the form skew-Hermitian plus real scalar,
hence $Z_0=0$. (ii) Since $Y+\theta Y\in\k$, we have $\bar\n\subeq\k+\n$, so $\g=\k+\aaa+\n$. The sum
is direct, since a skew-Hermitian upper triangular matrix with real diagonal vanishes.
\end{proof}

\begin{proposition}\label{prop:AN}
Let $A:=\exp\aaa$, $N:=\exp\n$ and $\bar N:=\exp\bar\n=\vartheta(N)$. Then $A$, $N$, $\bar N$ and $AN$ are
closed subgroups of $G$ with Lie algebras $\aaa$, $\n$, $\bar\n$ and $\aaa\oplus\n$, the maps
$\exp\colon\aaa\to A$, $\exp\colon\n\to N$ and $A\times N\to AN$ are diffeomorphisms, and $A$ normalizes $N$.
\end{proposition}

\begin{proof}
$\exp$ maps the real diagonal matrices diffeomorphically onto the positive diagonal matrices
and the strictly upper triangular matrices diffeomorphically onto the unipotent upper
triangular matrices, the inverse being the logarithm, a polynomial on unipotent matrices.
Hence $A$ and $N$ are closed. $A$ is a group since $\aaa$ is abelian, and $N$ is a group by the
Baker--Campbell--Hausdorff formula (\cite{HN12}, \S3.4), which is a finite sum of iterated
brackets on the nilpotent algebra $\n$. By Lemma~\ref{lem:triang}(i), $\Lie(N)=\n$. By
(\ref{eq:conj}), $\exp(H)\exp(Y)\exp(-H)=\exp(e^{\ad H}Y)$, so $A$ normalizes $N$. Finally, the
product of positive diagonal and unipotent upper triangular matrices is a diffeomorphism
onto the group of upper triangular matrices with positive diagonal, and $AN$ is the image of
the closed set $A\times N$.
\end{proof}

\begin{theorem}[Iwasawa decomposition]\label{thm:iwasawa}
The map $K\times A\times N\to G$, $(k,a,n)\mapsto kan$, is a diffeomorphism.
\end{theorem}

\begin{proof}
Gram--Schmidt orthonormalization of the columns of a matrix shows that
$\UU(n)\times\{\text{upper triangular, positive diagonal}\}\to\GL(n,\K)$, $(k,b)\mapsto kb$, is a
diffeomorphism. Our map is its restriction to the closed subset $K\times AN$, so it is injective
with closed image. Its differential at $(k,a,n)$ has image
$kan\cdot(\Ad((an)^{-1})\k+\aaa+\n)=kan\cdot\g$, since $\Ad(AN)$ preserves $\aaa\oplus\n$ and
$\g=\k\oplus\aaa\oplus\n$. So the image is open, and the map is onto since $G$ is connected.
\end{proof}

\subsection{The Weyl group}\label{sec:weyl}

\subsubsection{The groups $M$, $W$ and $\Pmin$}\label{ss:Pmin}
Let $M:=Z_K(\aaa):=\{k\in K\mid \forall H\in\aaa:\ \Ad(k)H=H\}$ and
$N_K(\aaa):=\{k\in K\mid\Ad(k)\aaa=\aaa\}$. Then $M$ is a compact group with Lie algebra $\m$, in
general not connected; for $\SL(n,\R)$ it consists of the diagonal matrices with entries $\pm1$. The group
$M$ preserves all root spaces, hence normalizes $N$ and $\bar N$. The group
\[\Pmin:=MAN\]
is called the \emph{minimal parabolic subgroup} determined by $(\aaa,\Delta^+)$. It is closed, with
Lie algebra $\m\oplus\aaa\oplus\n$, and $K\cap\Pmin=M$ by uniqueness in the Iwasawa decomposition.

\begin{lemma}\label{lem:weylfinite}
$M$ is normal in $N_K(\aaa)$, the group $W:=N_K(\aaa)/M$ acts faithfully on $\aaa$ and on $\aaa^*$,
it permutes $\Delta$, and it is finite.
\end{lemma}

\begin{proof}
For $k\in N_K(\aaa)$, $\Ad(k)\g^\alpha=\g^{k\alpha}$ with $(k\alpha)(H)=\alpha(\Ad(k)^{-1}H)$, so $N_K(\aaa)$ permutes
the finite set $\Delta$. The common kernel $\aaa_c$ of all roots is central in $\g$, so $\Ad(G)$
fixes it. If $k$ fixes all roots, it fixes $\aaa_c$ and acts trivially on $\aaa/\aaa_c$, hence,
being orthogonal, trivially on $\aaa$. So $W$ embeds into the permutation group of $\Delta$.
\end{proof}

$W$ is called the (\emph{restricted}) \emph{Weyl group}. We quote the following facts.
\begin{enumerate}
\item[(W1)] $\Delta$ is a (possibly non-reduced) root system in the subspace of $\aaa^*$ it spans,
and $W$ is its Weyl group, i.e.\ generated by the orthogonal reflections $s_\alpha$, $\alpha\in\Delta$
(\cite{Kn02}, \S VI.5, Cor.~6.53 and Thm.~6.57; \cite{Wa72}, \S1.1; \cite{He78}, Ch.~VII, \S2).
\item[(W2)] Every positive root is a non-negative integral combination of $\Sigma$. The reflections
$s_\alpha$, $\alpha\in\Sigma$, generate $W$, and $(W,\{s_\alpha\}_{\alpha\in\Sigma})$ is a Coxeter system
(\cite{HN12}, \S6.4; \cite{Bou456}, Ch.~VI, \S1).
\item[(W3)] $W$ acts simply transitively on the positive systems of $\Delta$. For $\alpha\in\Sigma$ the
reflection $s_\alpha$ permutes $\Delta^+\setminus\{\alpha,2\alpha\}$ (\cite{Kn02}, \S II.6; \cite{Bou456}, Ch.~VI, \S1).
\item[(W4)] For $\alpha\in\Delta$ the reflection $s_\alpha$ is represented by an element of
$\exp\big(\k\cap(\g^\alpha+\g^{-\alpha})\big)$ (\cite{Kn02}, \S VI.5, Prop.~6.52(c)).
\end{enumerate}
For the root systems of the examples in \S\ref{ss:examples}: $W$ is the symmetric group $S_n$
for $\SL(n,\K)$, acting by permutation of the diagonal entries, and $W=\{\1,s_\alpha\}$ for
$\SO(n,1)_o$.

\subsubsection{Conjugacy of Cartan subspaces}\label{ss:hunt}
The following lemma, due to G.A.~Hunt, is the main tool for computing fixed points of $A$.

\begin{lemma}\label{lem:hunt}
Let $\fl\subeq\g$ be a $\theta$-invariant subalgebra and $L\subeq K$ a compact subgroup with
$\Ad(L)\fl=\fl$ whose Lie algebra contains $\fl\cap\k$. Then any two maximal abelian subspaces of
$\fl\cap\p$ are conjugate under $\Ad(L)$.
\end{lemma}

\begin{proof}
Let $\aaa_1,\aaa_2$ be maximal abelian in $\fl\cap\p$. Choose $X_j\in\aaa_j$ whose centralizer in
$\fl\cap\p$ is $\aaa_j$; such elements exist since the $\ad H|_\fl$, $H\in\aaa_j$, are commuting
diagonalizable operators. The function $k\mapsto\la\Ad(k)X_2,X_1\ra$ attains its maximum on $L$ at
some $k_0$. Put $Y=\Ad(k_0)X_2$. For $Z\in\Lie(L)$, differentiating at $k_0$ in direction $Z$ gives
$0=\la[Z,Y],X_1\ra=\la Z,[X_1,Y]\ra$. Since $[X_1,Y]\in[\fl\cap\p,\fl\cap\p]\subeq\fl\cap\k\subeq\Lie(L)$, we may
take $Z=[X_1,Y]$, so $[X_1,Y]=0$ and $Y\in\aaa_1$. Then $\aaa_1$ centralizes $Y$, so
$\aaa_1\subeq\Ad(k_0)\aaa_2$, and equality holds by maximality.
\end{proof}

For $\fl=\g$ and $L=K$ we obtain that all Cartan subspaces are $K$-conjugate. So the data
$A$, $N$, $M$, $W$, $\Pmin$ are unique up to conjugation; for $\Pmin$ also the choice of $\Delta^+$
does not matter by (W3), since representatives of $W$ in $N_K(\aaa)$ permute the positive
systems.

\subsection{Notes on Section~\ref{ch:lie}}
The approach to linear Lie groups via closed subgroups of $\GL(V)$ follows Howe \cite{Ho83}; a
systematic account is \cite{HN12}, Part~I. For $\vartheta$-invariant groups the Cartan
decomposition is a direct consequence of the polar decomposition (\cite{HN12}, \S4.3), and the
Iwasawa decomposition can be obtained from the Gram--Schmidt procedure as above. For general
semisimple and reductive groups see \cite{HN12}, Ch.~13, \cite{Kn02}, Ch.~VI--VII,
\cite{Wa72}, \S1.1, and \cite{He78}, Ch.~VI. Restricted roots and their Weyl groups go back to
\'E.~Cartan; the facts (W1)--(W4) are proved in \cite{Kn02}, \S VI.5, and in
\cite{He78}, Ch.~VII. Lemma~\ref{lem:hunt} is Hunt's argument, cf.\ \cite{He78}, Ch.~V,
Lemma~6.3.
\section{Flag manifolds}\label{ch:flag}

Throughout this section $G\subeq\GL(V)$ is a $\vartheta$-invariant linear group
(\S\ref{ss:standing}) with the data $\k,\p,\aaa,\cP,\Delta,\Delta^+,\Sigma,\n,\bar\n,M,A,N,\bar N,W$ and
$\Pmin=MAN$ of Section~\ref{ch:lie}.

\subsection{Standard parabolic subgroups}\label{sec:ptheta}

\subsubsection{Definition}\label{ss:pthetadef}
For $\Theta\subeq\Sigma$ let $\Delta_\Theta:=\Delta\cap\Span\Theta$, $\Delta_\Theta^\pm:=\Delta_\Theta\cap\Delta^\pm$, and let
$W_\Theta\subeq W$ be generated by the $s_\alpha$, $\alpha\in\Theta$. Put
\[\p_\Theta:=\m\oplus\aaa\oplus\n\oplus\bigoplus_{\alpha\in\Delta^-_\Theta}\g^\alpha,\qquad
\fl_\Theta:=\p_\Theta\cap\theta\p_\Theta=\m\oplus\aaa\oplus\bigoplus_{\alpha\in\Delta_\Theta}\g^\alpha,\qquad
\bar\n_\Theta:=\bigoplus_{\alpha\in\Delta^+\setminus\Delta_\Theta}\g^{-\alpha},\]
and
\[P_\Theta:=N_G(\p_\Theta):=\{g\in G\mid\Ad(g)\p_\Theta=\p_\Theta\}.\]
The $P_\Theta$ are the \emph{standard parabolic subgroups}. We have $\p_\emptyset=\m\oplus\aaa\oplus\n$,
$\p_\Sigma=\g$ and $\g=\bar\n_\Theta\oplus\p_\Theta$.

\begin{proposition}\label{prop:ptheta}
Let $\Theta\subeq\Sigma$ and $S:=\Delta^+\cup\Delta^-_\Theta$.
\begin{enumerate}
\item[{\rm(i)}] $\p_\Theta$ and $\fl_\Theta$ are subalgebras of $\g$.
\item[{\rm(ii)}] $\Pmin\subeq P_\Theta$.
\item[{\rm(iii)}] $\p_\Theta$ is its own normalizer in $\g$. Hence $P_\Theta$ is a closed subgroup with
Lie algebra $\p_\Theta$, and $P_\Theta\neq P_{\Theta'}$ for $\Theta\neq\Theta'$.
\item[{\rm(iv)}] For $w\in W$ we have $w(S)=S$ iff $w\in W_\Theta$.
\item[{\rm(v)}] $P_\Theta=M\,(P_\Theta)_o$, and $(N_K(\aaa)\cap P_\Theta)/M=W_\Theta$.
\end{enumerate}
\end{proposition}

\begin{proof}
(i) Let $\beta,\gamma\in S\cup\{0\}$ with $\beta+\gamma\in\Delta^-$. In terms of simple roots (W2), every element
of $S\cup\{0\}$ has either only non-negative coefficients, or only non-positive coefficients
supported in $\Theta$. So the coefficients of $\beta$ and $\gamma$ at simple roots outside $\Theta$ are
$\ge0$, while those of $\beta+\gamma$ are $\le0$. Hence they vanish and $\beta+\gamma\in\Delta^-_\Theta$. Now use
Proposition~\ref{prop:weightshift}. The same argument applies to $\fl_\Theta$.

(ii) $\Ad(M)$ preserves $\g^0$ and every $\g^\alpha$, $\Ad(\exp H)$ acts on $\g^\alpha$ by $e^{\alpha(H)}$,
and $\Ad(\exp Y)=e^{\ad Y}$ preserves $\p_\Theta$ for $Y\in\n$ by (i).

(iii) The normalizer $\q$ of $\p_\Theta$ in $\g$ is $\ad\aaa$-invariant. If $0\neq Y\in\q\cap\g^{-\beta}$ with
$\beta\in\Delta^+\setminus\Delta_\Theta$, then $[Y,H]=\beta(H)Y\notin\p_\Theta$ for $H\in\aaa$ with $\beta(H)\neq0$, a
contradiction. So $\q=\p_\Theta$. The group $P_\Theta$ is the stabilizer of a point for the action of
$G$ on a Grassmannian of $\g$, hence closed, with Lie algebra
$\{Y\mid  \forall t:\ e^{t\ad Y}\p_\Theta=\p_\Theta\}=\q$.

(iv) $W_\Theta$ preserves $\Delta_\Theta$, and each $s_\alpha$, $\alpha\in\Theta$, permutes $\Delta^+\setminus\Delta_\Theta$ by
(W3). Conversely, if $w(S)=S$, then $w$ preserves $S\cap(-S)=\Delta_\Theta$ and $\Delta^+\setminus\Delta_\Theta$. By (W3)
for the root system $\Delta_\Theta$ with Weyl group $W_\Theta$, there is $u\in W_\Theta$ with
$uw(\Delta_\Theta^+)=\Delta^+_\Theta$. Then $uw(\Delta^+)=\Delta^+$, so $uw=\1$.

(v) Let $g=kan\in P_\Theta$. By (ii), $k\in K\cap P_\Theta$, so $\Ad(k)$ preserves $\fl_\Theta$ and $\fl_\Theta\cap\p$.
Thus $\aaa$ and $\Ad(k)\aaa$ are maximal abelian in $\fl_\Theta\cap\p$. Let $L$ be the closure of the group
generated by $\exp(\fl_\Theta\cap\k)$; it is a compact subgroup of $(P_\Theta)_o\cap K$. By
Lemma~\ref{lem:hunt} there is $h\in L$ with $\Ad(hk)\aaa=\aaa$. Then $hk\in N_K(\aaa)\cap P_\Theta$ represents
some $w$ with $w(S)=S$, so $w\in W_\Theta$ by (iv). By (W4), elements of $W_\Theta$ have representatives
in $\exp(\fl_\Theta\cap\k)\subeq(P_\Theta)_o$. Hence $hk\in M(P_\Theta)_o$, and $g\in M(P_\Theta)_o$. The last statement
follows from the same argument.
\end{proof}

\subsection{Highest weight points}\label{sec:hwp}

\begin{definition}\label{def:flag}
A point $x_o\in\Proj(V)$ is a \emph{highest weight point} if $\Pmin\cdot x_o=x_o$. Its orbit
$\cM=G\cdot x_o$ is called a \emph{flag manifold of $G$ in $\Proj(V)$}. A subgroup of $G$ is called
\emph{parabolic} if it is conjugate to one of the standard parabolic subgroups $P_\Theta$,
$\Theta\subeq\Sigma$.
\end{definition}

By Theorem~\ref{thm:basic} below, the stabilizers of points of flag manifolds are parabolic,
and by Proposition~\ref{prop:pluckerreal} every parabolic subgroup is the stabilizer of a point
of a flag manifold of $G$, in a suitable faithful projective realization. In
Theorem~\ref{thm:boreltits} we show that a subgroup is parabolic iff it contains a conjugate
of $\Pmin$, which is the usual definition.

For $G=\GL(n,\K)$, or $\SL(n,\K)$, and the realizations of \S\ref{sec:plucker}, the points
$[e_1\wedge\ldots\wedge e_j]$ and $x_k$ are highest weight points, since they are fixed by the upper
triangular group, which contains $\Pmin$. So the spaces of flags of Section~\ref{ch:flags} are
flag manifolds in this sense.

\begin{theorem}\label{thm:basic}
Let $x_o=[v_o]$ be a highest weight point and $\cM=G\cdot x_o$.
\begin{enumerate}
\item[{\rm(i)}] $v_o\in V^\lambda$ for some $\lambda\in\cP$, called the \emph{weight} of $x_o$, and $\n v_o=0$.
\item[{\rm(ii)}] $\la\lambda,\alpha\ra\ge0$ for $\alpha\in\Delta^+$, and for $0\neq Z\in\g^{-\alpha}$ we have $Zv_o=0$ iff
$\la\lambda,\alpha\ra=0$.
\item[{\rm(iii)}] Let $\Theta:=\{\alpha\in\Sigma\mid\la\lambda,\alpha\ra=0\}$. Then $\g_{x_o}=\p_\Theta$ and $G_{x_o}=P_\Theta$.
\item[{\rm(iv)}] $\cM=K\cdot x_o$, and the orbit maps induce diffeomorphisms
$K/(K\cap P_\Theta)\cong G/P_\Theta\cong\cM$ onto a closed submanifold of $\Proj(V)$ of dimension
$\sum_{\alpha\in\Delta^+\setminus\Delta_\Theta}m_\alpha$.
\end{enumerate}
\end{theorem}

\begin{proof}
(i) $A$ fixes $\K v_o$, so $v_o$ is a joint eigenvector of $\aaa$. Each $Y\in\n$ is nilpotent and
preserves $\K v_o$, so $Yv_o=0$.

(ii) For $0\neq Y\in\g^\alpha$, Proposition~\ref{prop:weightshift} and $Yv_o=0$, $(\theta Y)^*=-Y$ give
\[\|\theta Y\,v_o\|^2=-\Re\la v_o\mid Y\theta Y v_o\ra=-\Re\la v_o\mid[Y,\theta Y]v_o\ra
=\|Y\|^2\la\lambda,\alpha\ra\|v_o\|^2 ,\]
and $\theta\colon\g^\alpha\to\g^{-\alpha}$ is bijective.

(iii) $\g_{x_o}=\{Y\mid Yv_o\in\K v_o\}$ contains $\p_\emptyset$ and is $\ad\aaa$-invariant. For
$Z\in\g^{-\alpha}$, $\alpha\in\Delta^+$, we have $Zv_o\in V^{\lambda-\alpha}$, so $Z\in\g_{x_o}$ iff $Zv_o=0$. By (ii)
this holds for all or no $Z\in\g^{-\alpha}$, according to whether $\la\lambda,\alpha\ra=0$. Writing
$\alpha=\sum_{\beta\in\Sigma}c_\beta\beta$ with $c_\beta\ge0$, we have $\la\lambda,\alpha\ra=0$ iff $c_\beta=0$ for
$\beta\notin\Theta$, i.e.\ iff $\alpha\in\Delta_\Theta$. So $\g_{x_o}=\p_\Theta$. Then $G_{x_o}$ normalizes
$\g_{x_o}$, so $G_{x_o}\subeq P_\Theta$. Conversely, $G_{x_o}$ and $P_\Theta$ have the same identity
component, and $M\subeq G_{x_o}$, so $P_\Theta=M(P_\Theta)_o\subeq G_{x_o}$ by
Proposition~\ref{prop:ptheta}(v).

(iv) $\cM=KAN\cdot x_o=K\cdot x_o$ by Theorem~\ref{thm:iwasawa}, and $K/(K\cap P_\Theta)\to G/P_\Theta$ is a
bijection. The orbit map of the compact space $G/P_\Theta$ is an injective immersion, hence an
embedding (\S\ref{ss:homogeneous}). The dimension is $\dim\g-\dim\p_\Theta=\dim\bar\n_\Theta$.
\end{proof}

\begin{remark}\label{rem:onlyTheta}
The flag manifold is thus determined, up to equivariant diffeomorphism, by the set $\Theta$ of
simple roots orthogonal to the weight of $x_o$, and every stabilizer of a point of $\cM$ is
conjugate to $P_\Theta$. A highest weight point has a \emph{dominant} weight, i.e.\
$\la\lambda,\alpha\ra\ge0$ for all $\alpha\in\Sigma$.
\end{remark}

\subsection{Projective realizations}\label{sec:realization}

We show that every $G/P_\Theta$ is a flag manifold of $G$ in some $\Proj(E)$, for a faithful
representation of $G$. The idea is to embed the orbit of $\p_\Theta$ in the Grassmannian of $\g$
by the Pl\"ucker embedding.

\subsubsection{The Pl\"ucker realization}\label{ss:pluckerreal}
Let $\Theta\subeq\Sigma$ with $P_\Theta\neq G$, $k:=\dim_\R\p_\Theta$, and
$\lambda_\Theta:=\sum_{\alpha\in\Delta^+\setminus\Delta_\Theta}m_\alpha\alpha$. Equip $\g$ with $\la X,Y\ra=\Re\Tr(XY^*)$ and
$\bigwedge^k\g=\bigwedge^k_\R\g$ with the induced inner product. Let $V_\R$ be $V$ as a real Euclidean
space with $\Re\la\cdot\mid\cdot\ra$. Put
\[E:=\textstyle\bigwedge^k\g\oplus V_\R,\qquad\rho(g):=\textstyle\bigwedge^k\Ad(g)\oplus g,\qquad
w_o:=Y_1\wedge\ldots\wedge Y_k,\quad x_o:=[w_o\oplus0],\]
where $Y_1,\ldots,Y_k$ is a basis of $\p_\Theta$ consisting of joint eigenvectors of $\ad\aaa$.

\begin{proposition}\label{prop:pluckerreal}
\begin{enumerate}
\item[{\rm(i)}] $\rho$ is an isomorphism of Lie groups onto the closed connected subgroup
$G_E:=\rho(G)$ of $\GL(E)$, and $\rho\circ\vartheta=\vartheta_E\circ\rho$. So $G_E$ is $\vartheta_E$-invariant, and
its structure data are the images under $\rho$ of those of $G$.
\item[{\rm(ii)}] The stabilizer of $x_o$ in $G$ is $P_\Theta$. Hence $x_o$ is a highest weight point for
$G_E$, and $gP_\Theta\mapsto\rho(g)\cdot x_o$ is an equivariant diffeomorphism of $G/P_\Theta$ onto a flag
manifold of $G_E$ in $\Proj(E)$.
\item[{\rm(iii)}] The weight of $x_o$ is $\lambda_\Theta$, and the weight space of $\lambda_\Theta$ in $\bigwedge^k\g$ is
$\R w_o$.
\end{enumerate}
\end{proposition}

\begin{proof}
(i) $\rho$ is injective because of its second component. If $\rho(g_n)\to(S,T)$, then $g_n\to T\in G$
and $S=\bigwedge^k\Ad(T)$, so $G_E$ is closed, and $\rho^{-1}$ is continuous. One checks
$\Ad(g)^*=\Ad(g^*)$ for the inner product on $\g$, and $(\bigwedge^kT)^*=\bigwedge^k(T^*)$. Hence
$\rho(g)^*=\rho(g^*)$. Consequently $\rho(g)$ is orthogonal iff $g\in K$, $d\rho$ maps $\k,\p$ onto
the corresponding parts of $\Lie(G_E)$, and $d\rho$ maps $\aaa$, root spaces and all derived
objects onto those of $G_E$.

(ii) Decomposable vectors are proportional iff they span the same subspace, so
$\rho(g)\cdot x_o=x_o$ iff $\Ad(g)\p_\Theta=\p_\Theta$, i.e.\ $g\in P_\Theta$. Since $\Pmin\subeq P_\Theta$
(Proposition~\ref{prop:ptheta}(ii)) and, by (i), the minimal parabolic subgroup of $G_E$ is
$\rho(\Pmin)$, the point $x_o$ is a highest weight point for $G_E$. Now Theorem~\ref{thm:basic}(iv),
applied to $G_E$, gives the diffeomorphism.

(iii) For $H\in\aaa$, the derivation induced by $\ad H$ multiplies $w_o$ by the sum of the
eigenvalues on $\p_\Theta$, which is $\lambda_\Theta(H)$, since the contributions of $\Delta_\Theta^+$ and
$\Delta_\Theta^-$ cancel. Choose $H\in\aaa$ with $\alpha(H)=0$ for $\alpha\in\Theta$ and $\alpha(H)>0$ for
$\alpha\in\Sigma\setminus\Theta$. Then $\ad H$ vanishes on $\fl_\Theta$, is positive on
$\n_\Theta:=\theta\bar\n_\Theta$ and negative on $\bar\n_\Theta$. In a basis of $\g$ of joint eigenvectors
extending $Y_1,\ldots,Y_k$, the wedge products of $k$ basis vectors are weight vectors, and the
$H$-value of their weight is at most $\lambda_\Theta(H)$, the sum of all positive eigenvalues, with
equality only for $\pm w_o$. So the weight space is $\R w_o$, and $\lambda_\Theta\neq0$.
\end{proof}

\begin{corollary}\label{cor:proximal}
Let $E_n:=(\bigwedge^k\g)^{\otimes n}\oplus V_\R$ with $\rho_n(g):=(\bigwedge^k\Ad g)^{\otimes n}\oplus g$. Then
Proposition~\ref{prop:pluckerreal} holds for $(E_n,\rho_n,[w_o^{\otimes n}\oplus0],n\lambda_\Theta)$, and for
large $n$ the weight space of $n\lambda_\Theta$ in $E_n$ is the line $\R(w_o^{\otimes n}\oplus 0)$.
\end{corollary}

\begin{proof}
The same proof applies; for large $n$, $n\lambda_\Theta$ is not one of the finitely many weights of
$V$.
\end{proof}

A highest weight point whose weight space is one-dimensional is called \emph{proximal}. The
corollary shows that every flag manifold has a proximal projective realization.

\begin{remark}[Irreducible realizations]\label{rem:GGKW}
Alternatively one can use irreducible representations of $\Ad(G)$. By results of Tits
\cite{Ti71}, in the form of \cite{GGKW17}, Lemma~3.2 and Prop.~3.3, for suitable dominant
weights $\chi$ with $\{\alpha\in\Sigma\mid\la\chi,\alpha\ra>0\}=\Sigma\setminus\Theta$ there is an irreducible proximal
representation with highest weight $\chi$, and the stabilizer of its highest weight line is
$P_\Theta$. Note that \cite{GGKW17} index parabolic subgroups by the complement of $\Theta$. For
complex groups this is the classical realization of $G/P_\Theta$ by highest weight
representations (\cite{HN12}, \S7.3; \cite{FH91}, Lecture~23).
\end{remark}

\begin{example}[Classical realizations]\label{ex:classical}
For $G=\SL(n,\K)$ the vector $e_1\wedge\ldots\wedge e_j$ has weight $\omega_j:=\eps_1+\ldots+\eps_j$, and
$\la\omega_j,\alpha_i\ra=0$ iff $i\neq j$. So $[e_1\wedge\ldots\wedge e_j]$ realizes
$G/P_{\Sigma\setminus\{\alpha_j\}}=\cG(j,\K^n)$. Tensor products of highest weight vectors are highest weight
vectors, with the sum of the weights. Hence $x_k$ of \S\ref{ss:segre} realizes
$G/P_{\Sigma\setminus\{\alpha_{k_1},\ldots,\alpha_{k_m}\}}=\cF_k(\K^n)$.
\end{example}

\begin{remark}[Abstract flag manifolds]\label{rem:nonlinear}
By Theorem~\ref{thm:basic} and Proposition~\ref{prop:pluckerreal}, the flag manifolds of $G$ are,
up to equivariant diffeomorphism, exactly the homogeneous spaces $G/P_\Theta$, $\Theta\subeq\Sigma$, and
the parabolic subgroups are exactly the stabilizers of points in flag manifolds of $G$ in
faithful projective realizations. Since the center $Z(G)$ is contained in
every $P_\Theta$ (it centralizes $\p_\Theta$), the spaces $G/P_\Theta$ depend only on $\Ad(G)$. For a
connected real reductive group $G$ in the sense of \cite{Kn02}, \S VII.2, the group $\Ad(G)$ is a
$\vartheta$-invariant linear group for a suitable inner product on $\g$, and one defines the flag
manifolds of $G$ as those of $\Ad(G)$.
\end{remark}

\subsection{Fixed points of $A$ and local coordinates}\label{sec:Afixed}

Let $\cM=G\cdot x_o$ be a flag manifold with $G_{x_o}=P_\Theta$, and let
$\cF_\cM:=\{x\in\cM\mid A\cdot x=x\}$.

\begin{proposition}\label{prop:Afixed}
$N_K(\aaa)$ acts transitively on $\cF_\cM$, $M$ fixes $\cF_\cM$ pointwise, and
\[W/W_\Theta\to\cF_\cM,\qquad wW_\Theta\mapsto wx_o:=k\cdot x_o\quad(k\in N_K(\aaa)\text{ representing }w),\]
is a bijection. In particular $\cF_\cM$ is finite.
\end{proposition}

\begin{proof}
$N_K(\aaa)$ normalizes $A$, so it permutes $\cF_\cM$, and $M$ fixes $k\cdot x_o$ since $k^{-1}Mk=M$. Let
$x,y\in\cF_\cM$ and $y=k_1\cdot x$ with $k_1\in K$. Put $\fl_y:=\g_y\cap\theta\g_y$. Then $\aaa\subeq\fl_y\cap\p$,
and $\Ad(k_1)\aaa\subeq\Ad(k_1)\fl_x=\fl_y$. Both are maximal abelian in $\fl_y\cap\p$. Let $L$ be the
closure of the group generated by $\exp(\fl_y\cap\k)$, a compact subgroup of $K\cap G_y$. By
Lemma~\ref{lem:hunt} there is $h\in L$ with $hk_1\in N_K(\aaa)$, and $hk_1\cdot x=y$. The stabilizer of
$x_o$ in $W$ is $W_\Theta$ by Theorem~\ref{thm:basic}(iii) and Proposition~\ref{prop:ptheta}(v).
\end{proof}

\subsubsection{The big cell}\label{ss:bigcell}
Since $\g=\bar\n_\Theta\oplus\p_\Theta$, Lemma~\ref{lem:productchart} shows that $Y\mapsto\exp(Y)\cdot x_o$ maps a
neighborhood of $0$ in $\bar\n_\Theta$ diffeomorphically onto a neighborhood of $x_o$ in $\cM$. For
$G=\GL(n,\K)$ and full flags this is the chart of \S\ref{ss:fullflagchart}. We shall see in
Corollary~\ref{cor:bruhat} that $\bar N\cdot x_o=\exp(\bar\n_\Theta)\cdot x_o$ is open and dense in $\cM$ and
diffeomorphic to $\bar\n_\Theta$.

\subsection{Compact projective orbits}\label{sec:compactorbits}

As explained in \S\ref{ss:whynot}, compactness of an orbit does not make it a flag manifold.
We now determine exactly how compact orbits differ from flag manifolds.

\begin{lemma}\label{lem:ANfix}
Every non-empty closed $AN$-invariant subset $C\subeq\Proj(V)$ contains a point $y=[v]$ with
$v\in V^\mu$ for some $\mu\in\cP$ and $\n v=0$; in particular $y$ is $AN$-fixed. If $y$ is $AN$-fixed,
then $G\cdot y=K\cdot y$ is compact. So the compact $G$-orbits are exactly the orbits through
$AN$-fixed points.
\end{lemma}

\begin{proof}
Apply Lemma~\ref{lem:fixedpoint} with $X=X_o$; the eigenspaces of $X_o$ are the $V^\mu$
(\S\ref{ss:positive}). The second claim follows from $G=KAN$.
\end{proof}

Flag manifolds are the orbits through $\Pmin$-fixed points. Hence the difference lies
entirely in the group $M$. For an $AN$-fixed point $y=[v]$ with $v\in V^\lambda$, the proof of
Theorem~\ref{thm:basic}(i),(ii) applies unchanged, since it only uses $\n v=0$. Put
\[\Theta(y):=\{\alpha\in\Sigma\mid\la\lambda,\alpha\ra=0\},\qquad\m_y:=\{Z\in\m\mid Zv\in\K v\},\]
the latter being the Lie algebra of $M_y=M\cap G_y$.

\begin{proposition}\label{prop:compactstructure}
Let $y=[v]$ be $AN$-fixed with $v\in V^\lambda$, $\Theta:=\Theta(y)$ and $\cO:=G\cdot y$.
\begin{enumerate}
\item[{\rm(i)}] $\g_y=\m_y\oplus\aaa\oplus\n\oplus\bigoplus_{\alpha\in\Delta^+_\Theta}\g^{-\alpha}$; in particular
$\p_\Theta=\m+\g_y$.
\item[{\rm(ii)}] $G_y\subeq P_\Theta$ and $P_\Theta\cdot y=M\cdot y$.
\item[{\rm(iii)}] $g\cdot y\mapsto gP_\Theta$ is a well-defined $G$-equivariant fiber bundle $\cO\to G/P_\Theta$ with
fiber $M\cdot y$, and $\dim\cO=\sum_{\alpha\in\Delta^+,\la\lambda,\alpha\ra>0}m_\alpha+\dim\m-\dim\m_y$.
\end{enumerate}
\end{proposition}

\begin{proof}
(i) As in the proof of Theorem~\ref{thm:basic}(iii).

(ii) Let $g=kan\in G_y$; then $k\in K\cap G_y$. Put $\fl_y:=\g_y\cap\theta\g_y=\m_y\oplus\aaa\oplus\bigoplus_{\alpha\in
\Delta_\Theta}\g^\alpha$. Arguing as in Proposition~\ref{prop:Afixed} we find $h\in(G_y)_o\cap K$ with
$hk\in N_K(\aaa)$. Then $\Ad(hk)$ preserves $\g_y$ and maps $\g_y\cap\g^\alpha$ onto $\g_y\cap\g^{w\alpha}$, where
$w$ is the class of $hk$. The roots $\alpha$ with $\g_y\cap\g^\alpha\neq0$ form $S=\Delta^+\cup\Delta^-_\Theta$, so
$w(S)=S$, and $\Ad(hk)$ preserves $\p_\Theta=\g^0\oplus\bigoplus_{\alpha\in S}\g^\alpha$. Thus $hk\in P_\Theta$.
Moreover $h\in(G_y)_o\subeq(P_\Theta)_o$ since $\g_y\subeq\p_\Theta$. Hence $g\in P_\Theta$.
For the second claim let $Q:=(P_\Theta)_o$. By (i), $\dim Q/Q_y=\dim\m-\dim\m_y=\dim M_o/(M_o)_y$.
The injective immersion $M_o/(M_o)_y\to Q/Q_y$ between manifolds of the same dimension is
open, and its image is compact, hence closed. So $Q\cdot y=M_o\cdot y$, and
$P_\Theta\cdot y=MQ\cdot y=M\cdot y$ by Proposition~\ref{prop:ptheta}(v).

(iii) By (ii), $\cO\cong G/G_y\to G/P_\Theta$ is well defined, with fiber $P_\Theta/G_y\cong P_\Theta\cdot y=M\cdot
y$. Local trivializations are given by $(\exp(Y)P_\Theta,pG_y)\mapsto\exp(Y)pG_y$ for $Y$ near $0$ in
$\bar\n_\Theta$, using the chart of \S\ref{ss:bigcell}. The dimension follows from (i).
\end{proof}

To decide when the fiber $M\cdot y$ is a point we need some information on the component group
of $M$. Let $V_\C=V$ if $\K=\C$, and let $V_\C$ be the complexification of $V$ if $\K=\R$. Write
$V_\C^\mu$ for the joint eigenspaces of $\aaa$ on $V_\C$.

\begin{lemma}\label{lem:Mtorus}
Let $S$ be the closure of $\exp(i\aaa)$ in $\GL(V_\C)$. Then $S$ is a compact torus which acts on
every $V_\C^\mu$ by scalars, and $M\subeq M_oS$.
\end{lemma}

\begin{proof}
$S$ is a closed connected abelian subgroup of $\UU(V_\C)$, and $\exp(iH)$ acts on $V_\C^\mu$ by
$e^{i\mu(H)}$. Let $\uu:=\k+i\p$, a Lie algebra of skew-Hermitian operators, $U$ the group
generated by $\exp\uu$, and $\bar U$ its closure, a compact connected group containing $K$, hence
$M$. Every $m\in M$ centralizes $S$. We use three facts on compact groups (\cite{HN12},
Ch.~12; \cite{Kn02}, \S\S IV.4, IV.5, IV.8): $\uu=\fz(\uu)\oplus[\uu,\uu]$ with the center $\fz(\uu)$ of $\uu$ and  semisimple $[\uu,\uu]$; the group $U_1$ generated by
$\exp[\uu,\uu]$ is compact; the centralizer of a torus in a compact connected group is
connected. Let $T$ be the closure of the group generated by $\exp\fz(\uu)$. Then $\bar U=U_1T$, with
$T$ central, so $\Lie\bar U=[\uu,\uu]+\Lie T$. The centralizer of $i\aaa$ in $\uu$ is contained in
$\m+i\aaa$: its elements lie in $\g^0+i\g^0$ and are skew-Hermitian. In particular
$\exp\fz(\uu)\subeq M_o\exp(i\aaa)$, and $T\subeq M_oS$. Therefore $\Lie Z_{\bar U}(S)\subeq\m+i\aaa+\Lie T$,
and since $Z_{\bar U}(S)$ is connected, $M\subeq Z_{\bar U}(S)\subeq M_o\exp(i\aaa)T\subeq M_oS$.
\end{proof}

\begin{theorem}\label{thm:compactorbits}
Let $\cO\subeq\Proj(V)$ be a compact $G$-orbit. Then $\cO$ contains $AN$-fixed points, and the
following are equivalent:
\begin{enumerate}
\item[{\rm(a)}] $\cO$ is a flag manifold of $G$;
\item[{\rm(b)}] $\m v\subeq\K v$ for every $AN$-fixed point $[v]\in\cO$;
\item[{\rm(c)}] $\m v\subeq\K v$ for some $AN$-fixed point $[v]\in\cO$;
\item[{\rm(d)}] $\dim\cO=\sum_{\alpha\in\Delta^+,\la\lambda,\alpha\ra>0}m_\alpha$, where $\lambda$ is the weight of some
$AN$-fixed point of $\cO$;
\item[{\rm(e)}] $A$ has only finitely many fixed points on $\cO$.
\end{enumerate}
In this case every $AN$-fixed point of $\cO$ is a highest weight point.
\end{theorem}

\begin{proof}
(a)$\Rightarrow$(e) is Proposition~\ref{prop:Afixed}. (e)$\Rightarrow$(b): for an $AN$-fixed $y$, the
connected set $M_o\cdot y$ consists of $A$-fixed points, so it is finite, hence $\{y\}$, and
$\m\subeq\g_y$. (b)$\Rightarrow$(c) by Lemma~\ref{lem:ANfix}, and (c)$\Leftrightarrow$(d) by
Proposition~\ref{prop:compactstructure}(iii). (c)$\Rightarrow$(a): $M_o$ preserves $\K v$, and by
Lemma~\ref{lem:Mtorus} every $m\in M$ is of the form $m_os$ with $s$ acting on $V_\C^\lambda\ni v$ by a
scalar. So $mv\in\C v\cap V=\K v$. Thus $y=[v]$ is fixed by $MAN$. The argument shows the last
statement.
\end{proof}

\begin{corollary}\label{cor:compactcomplex}
If $\m$ acts on $V^\lambda$ by scalars for all $\lambda\in\cP$, e.g.\ if $\m=0$ or in the complex case
\S\ref{ss:examples}(b), then every compact $G$-orbit in $\Proj(V)$ is a flag manifold.
\end{corollary}

Condition (e) is dynamical. For a generic $X\in\aaa$ the fixed points of the flow $\Phi_X$ on
$\Proj(V)$ are $A$-fixed. So among the compact orbits, flag manifolds are those on which the
flows of generic elements of $\aaa$ have isolated fixed points. The torus example of
\S\ref{ss:whynot} is the extreme case: $\aaa=0$, $G/P_\Theta$ is a point, and the orbit is the fiber
$M\cdot y$.

\begin{example}[Degenerate planes]\label{ex:degenerate}
Let $G=\SO(n,1)_o$, $n\ge3$, as in \S\ref{ss:examples}(c), act on $V=\bigwedge^2\R^{n+1}$. The vector
$v=e_1\wedge f_+$ has weight $\alpha$, and $2\alpha$ is not a weight, so $\n v=0$ and $y=[v]$ is
$AN$-fixed with $\Theta(y)=\emptyset$. But $\m=\so(n-1)$ moves $v$ in $V^\alpha=\Span\{e_i\wedge f_+\mid i<n\}$, and
$M\cdot y\cong\Proj(\R^{n-1})$. So $\cO=G\cdot y$ is a compact orbit of dimension $2n-3$, fibered over the
sphere $S^{n-1}=G/\Pmin$ of null lines with fiber $\Proj(\R^{n-1})$. It is the Pl\"ucker image of
the set of planes $\Span\{u,w\}$ with $w$ null and $u\perp_\beta w$ spacelike, and it is not a flag
manifold. Its $A$-fixed points form two copies of $\Proj(\R^{n-1})$.
\end{example}

\subsection{Complex flag manifolds}\label{sec:complex}

Suppose $\K=\C$ and $\g$ is a complex subspace of $\gl(V)$, i.e.\ $G$ is a complex linear group. By
\S\ref{ss:examples}(b), $\m=i\aaa$, $\h=\aaa\oplus i\aaa$ is a Cartan subalgebra, and $\bb:=\p_\emptyset$ is a Borel
subalgebra. Since $\k=i\p$, the subspace $i\aaa$ is maximal abelian in $\k$, so $T:=\exp(i\aaa)$ is a
maximal torus of the compact connected group $K$: the closure of $T$ is a torus whose Lie
algebra is abelian and contains $i\aaa$, hence equals $i\aaa$. Since $\Ad$ is complex linear,
$M=Z_K(\aaa)=Z_K(i\aaa)=Z_K(T)$, and the centralizer of a maximal torus in a compact connected group is
the torus itself (\cite{HN12}, Ch.~12; \cite{Kn02}, \S IV.5). Hence $M=T$ is connected, and
$\Pmin=B:=TAN$ is the \emph{Borel subgroup}. All $\p_\Theta$
are complex subalgebras, the $P_\Theta$ are complex subgroups, and the flag manifolds $G/P_\Theta$ are
compact complex submanifolds of $\Proj(V)$.

\begin{proposition}\label{prop:complexcase}
For a complex linear $\vartheta$-invariant group $G$, the flag manifolds of $G$ in $\Proj(V)$ are
exactly the compact $G$-orbits.
\end{proposition}

\begin{proof}
Corollary~\ref{cor:compactcomplex}.
\end{proof}

A compact $G$-orbit in $\Proj(V)$ is a compact complex submanifold, so by Chow's theorem
(\cite{GH78}, Ch.~1, \S3) it is a projective algebraic variety. A Zariski closed
subgroup $Q$ of a connected complex reductive algebraic group $G$ is parabolic iff $G/Q$ is compact
(i.e.\ projective), iff $Q$ contains a Borel subgroup (\cite{Bo91}, \S11.2; \cite{Hu75}, \S21.3). This is the usual
definition in the complex case, and Proposition~\ref{prop:complexcase} is its projective
version.

\subsection{Real forms of complex flag manifolds}\label{sec:realforms}

Let $V$ be real and $G\subeq\GL(V)$ a $\vartheta$-invariant linear group, and suppose that the group
generated by $\exp(\g_\C)$ in $\GL(V_\C)$ is closed. Call it $G_\C$. Complex conjugation $\sigma$ of
$V_\C$ induces an antiholomorphic involution of $\Proj(V_\C)$ with fixed point set $\Proj(V)$.

\begin{proposition}\label{prop:realpoints}
Let $x_o\in\Proj(V)$ be a highest weight point for $G$. Then $\cM_\C:=G_\C\cdot x_o$ is a complex
flag manifold, and $\cM=G\cdot x_o$ is the connected component of $x_o$ in the set
$\cM_\C\cap\Proj(V)$ of real points, with $\dim_\R\cM=\dim_\C\cM_\C$.
\end{proposition}

\begin{proof}
The complex subalgebra $(\m\oplus\aaa\oplus\n)_\C$ stabilizes $\C v_o$. Let $\ttt\subeq\m$ be maximal abelian.
Then $\h=\ttt\oplus\aaa$ is a Cartan subalgebra of $\g$ (\cite{Kn02}, \S VI.6), and $\aaa':=\aaa\oplus i\ttt$ is
a Cartan subspace of $\g_\C\cap\p(V_\C)=\p\oplus i\k$. Order the roots of $(\g_\C,\h_\C)$ so that a root is
positive if its restriction to $\aaa$ is positive, or if it vanishes on $\aaa$ and is positive on $i\ttt$
for a chosen positive system of $(\m_\C,\ttt_\C)$. The resulting minimal parabolic subalgebra of $\g_\C$
is $\bb_\m\oplus\aaa_\C\oplus\n_\C$, where $\bb_\m$ is a Borel subalgebra of $\m_\C$, and it is contained in
$(\m\oplus\aaa\oplus\n)_\C$. So $x_o$ is a highest weight point for $G_\C$ with respect to $\aaa'$, and $\cM_\C$
is a complex flag manifold by Definition~\ref{def:flag} and Theorem~\ref{thm:basic}. The real points form the fixed
set of an antiholomorphic involution of $\cM_\C$, a closed submanifold of real dimension
$\dim_\C\cM_\C$. For a real point $x$, the stabilizer of $x$ in $G_\C$ is $\sigma$-stable, so its Lie
algebra is $\g_x\oplus i\g_x$, and $\dim_\R G\cdot x=\dim_\C\cM_\C$. So the $G$-orbits of real points are
open, hence also closed, and they are the connected components.
\end{proof}

For $T=\SO(2)$ acting on $\Proj(\R^2)$ the complex orbit $T_\C\cdot(1:0)$ is
$\Proj(\C^2)\setminus\{(1:\pm i)\}$, which is not compact. This shows again that $\Proj(\R^2)$ is not a
flag manifold of $T$.

\subsection{Notes on Section~\ref{ch:flag}}
The definition of real flag manifolds through highest weight points and their Pl\"ucker
realizations was first used in \cite{Hi26}. Classically, real parabolic subgroups are defined as
subgroups containing a conjugate of a minimal parabolic subgroup, or algebraically as real
points of parabolic subgroups of algebraic groups; see \cite{Wa72}, \S1.2, \cite{Kn02},
\S VII.7, and \cite{BT65}. Proposition~\ref{prop:ptheta} is standard (\cite{Wa72}, \S1.2;
\cite{Kn02}, \S VII.7). Proximal representations (Corollary~\ref{cor:proximal},
Remark~\ref{rem:GGKW}) are basic in the theory of discrete subgroups and Anosov
representations \cite{GGKW17}; their existence goes back to Tits \cite{Ti71}. For complex
groups, the realization of $G/P$ as the orbit of a highest weight line is part of the
Borel--Weil theory (\cite{FH91}, Lecture~23). The characterization of flag manifolds among
compact orbits in \S\ref{sec:compactorbits} is written for these notes; for the structure of
$M$ used there, compare the classical result $M=M_oF$ with $F=K\cap\exp(i\aaa)$ in \cite{Kn02},
\S VII.5. Proposition~\ref{prop:realpoints} relates our flag manifolds to the real points of
complex flag varieties, which is the point of view of \cite{BT65} (see Section~\ref{ch:outlook}).
\section{The Bruhat decomposition}\label{ch:bruhat}

Throughout this section $G\subeq\GL(V)$ is a $\vartheta$-invariant linear group and $\cM=G\cdot x_o\subeq\Proj(V)$
a flag manifold with $G_{x_o}=P_\Theta$. We study the flows on $\cM$ generated by elements of $\aaa$.

\subsection{Special flows}\label{sec:special}

\begin{definition}\label{def:special}
$X\in\aaa$ is \emph{special} if $\alpha(X)<0$ for all $\alpha\in\Delta^+$ and $\mu(X)\neq\nu(X)$ for all
$\mu\neq\nu$ in $\cP$. The flow $\Phi_X(t,x)=e^{tX}\cdot x$ on $\Proj(V)$ and on $\cM$ is then called a
\emph{special flow}.
\end{definition}

Special elements form an open dense subset of the negative Weyl chamber. For special $X$ the
eigenspaces of $X$ are the weight spaces $V^\mu$, so the fixed points of $\Phi_X$ in $\Proj(V)$ are the
points of $\bigcup_\mu\Proj(V^\mu)$, i.e.\ the $A$-fixed points. On $\cM$ the fixed point set is
\[\cF_\cM=W\cdot x_o\cong W/W_\Theta\]
by Proposition~\ref{prop:Afixed}. By Proposition~\ref{prop:gradient}, $\Phi_X$ is the negative
gradient flow on $\cM$ of $f_X([v])=-\frac12\la Xv\mid v\ra/\la v\mid v\ra$ for the metric induced
by the Fubini--Study metric. By Theorem~\ref{thm:compactorbits}, among the compact $G$-orbits
in $\Proj(V)$ the flag manifolds are exactly those on which a special flow has only finitely
many fixed points. For $x\in\cF_\cM$ let $\cW^s_\cM(x)$ and $\cW^u_\cM(x)$ be its stable and unstable
sets in $\cM$.

\subsection{Linearizing charts}\label{sec:linchart}

\subsubsection{Root spaces at a fixed point}
Let $x=k\cdot x_o\in\cF_\cM$, $k\in N_K(\aaa)$. Then $\g_x=\Ad(k)\p_\Theta$ is the sum of $\g^0$ and of the root
spaces it contains, and every root space either lies in $\g_x$ or meets it trivially. Put
\[\n_x^\pm:=\bigoplus\{\g^\alpha\mid\alpha\in\Delta^\pm,\ \g^\alpha\not\subeq\g_x\}.\]
Then $\n_x^+\subeq\n$, $\n_x^-\subeq\bar\n$, and $\g=\n^-_x\oplus\g_x\oplus\n_x^+$. Let $B^\pm_r$ be the open ball of
radius $r$ in $\n^\pm_x$.

\begin{lemma}[Linearizing charts]\label{lem:linchart}
Let $X$ be special, $x\in\cF_\cM$, $c:=\min_{\alpha\in\Delta}|\alpha(X)|$, and
$\varphi_x(Y,Z):=\exp(Y)\exp(Z)\cdot x$ for $Y\in\n_x^-$, $Z\in\n_x^+$.
\begin{enumerate}
\item[{\rm(i)}] For some $r>0$, $\varphi_x$ maps $B_r^-\times B_r^+$ diffeomorphically onto an open
neighborhood of $x$ in $\cM$.
\item[{\rm(ii)}] $e^{tX}\cdot\varphi_x(Y,Z)=\varphi_x(e^{t\ad X}Y,e^{t\ad X}Z)$.
\item[{\rm(iii)}] For $t\ge0$: $\|e^{t\ad X}Z\|\le e^{-ct}\|Z\|$ on $\n_x^+$ and $\|e^{t\ad X}Y\|\ge e^{ct}\|Y\|$ on
$\n_x^-$.
\end{enumerate}
\end{lemma}

\begin{proof}
(i) is Lemma~\ref{lem:productchart}, since $\n_x^-\oplus\n_x^+$ is a complement of $\g_x$. (ii) follows
from (\ref{eq:conj}) and $e^{tX}\cdot x=x$. (iii) $\ad X$ is selfadjoint and acts on $\g^\alpha$ by $\alpha(X)$,
which is $\le-c$ on $\n_x^+$ and $\ge c$ on $\n_x^-$.
\end{proof}

So near each fixed point the special flow is linear in suitable coordinates, contracting in the
$\n_x^+$-directions and expanding in the $\n_x^-$-directions. This replaces the stable manifold
theorem of the general theory of hyperbolic fixed points.

\subsection{Bruhat cells}\label{sec:cells}

\begin{theorem}\label{thm:stableunstable}
Let $X$ be special.
\begin{enumerate}
\item[{\rm(i)}] $\cM=\bigcup_{x\in\cF_\cM}\cW^s_\cM(x)=\bigcup_{x\in\cF_\cM}\cW^u_\cM(x)$, disjointly.
\item[{\rm(ii)}] $\cW^s_\cM(x)=N\cdot x$ and $\cW^u_\cM(x)=\bar N\cdot x$ for $x\in\cF_\cM$.
\item[{\rm(iii)}] Every $x=wx_o\in\cF_\cM$ is a hyperbolic fixed point: the linearization of the flow at
$x$ has the eigenvalues $\alpha(X)$, with multiplicity $m_\alpha$, for the roots $\alpha$ with
$w^{-1}\alpha\notin\Delta^+\cup\Delta_\Theta$.
\end{enumerate}
\end{theorem}

\begin{proof}
(i) The limits exist by Proposition~\ref{prop:limits} and are fixed points in the closed set $\cM$.

(iii) $\g_x=\Ad(k)\p_\Theta$ contains $\g^0$, so $T_x\cM\cong\g/\g_x\cong\n_x^-\oplus\n_x^+$, and $e^{tX}$ acts on the image
of $\g^\alpha$ by $e^{t\alpha(X)}$. Moreover $\g^\alpha\not\subeq\g_x$ iff $w^{-1}\alpha\notin\Delta^+\cup\Delta^-_\Theta$.

(ii) For $Y\in\n$, $e^{tX}\exp(Y)\cdot x=\exp(e^{t\ad X}Y)\cdot x\to x$ as $t\to\infty$. So $N\cdot x\subeq\cW^s_\cM(x)$.
Conversely, let $y\in\cW^s_\cM(x)$, choose $r$ as in Lemma~\ref{lem:linchart}, and $t_0$ such that
$e^{tX}\cdot y\in O':=\varphi_x(B^-_{r/2}\times B^+_{r/2})$ for $t\ge t_0$. Write $e^{t_0X}\cdot y=\varphi_x(Y,Z)$ with
$Y\in B^-_{r/2}$, $Z\in B^+_{r/2}$. If $Y\neq0$, there is a smallest $s^*>0$ with
$\|e^{s^*\ad X}Y\|=r/2$. Then $(e^{s^*\ad X}Y,e^{s^*\ad X}Z)\in B^-_r\times B^+_r$ is mapped by $\varphi_x$ to
$e^{(t_0+s^*)X}\cdot y\in O'$, and injectivity of $\varphi_x$ on $B^-_r\times B^+_r$ gives
$\|e^{s^*\ad X}Y\|<r/2$, a contradiction. So $Y=0$, $e^{t_0X}\cdot y\in N\cdot x$, and $y\in N\cdot x$ since
$e^{-t_0X}$ normalizes $N$ and fixes $x$. The special element $-X$ for the positive system $\Delta^-$
gives $\cW^u_\cM(x)=\bar N\cdot x$.
\end{proof}

For $w\in W$ put
\[\n_w:=\bigoplus_{\alpha\in\Delta^+,\ w^{-1}\alpha\in\Delta^-\setminus\Delta_\Theta}\g^\alpha,\qquad
d(w):=\dim\n_w=\sum_{\alpha\in\Delta^+,\ w^{-1}\alpha\in\Delta^-\setminus\Delta_\Theta}m_\alpha .\]
Since $W_\Theta$ permutes $\Delta^-\setminus\Delta_\Theta$, $d(w)$ depends only on $wW_\Theta$.

\begin{corollary}[Bruhat decomposition]\label{cor:bruhat}
Let $k_1,\ldots,k_l\in N_K(\aaa)$ represent $W/W_\Theta$. Then
\[G=\bigsqcup_{j=1}^lNk_jP_\Theta,\qquad\cM=\bigsqcup_{wW_\Theta\in W/W_\Theta}N\cdot wx_o .\]
The \emph{Bruhat cell} $N\cdot wx_o$ is the image of $\n_w$ under $Y\mapsto\exp(Y)\cdot wx_o$, which is a
diffeomorphism; so $N\cdot wx_o\cong\R^{d(w)}$. The opposite cells $\bar N\cdot wx_o$ give a second
decomposition, with $\dim\bar N\cdot wx_o=\dim\cM-d(w)$. In particular, $N\cdot x_o=\{x_o\}$, and the
\emph{big cell} $\bar N\cdot x_o=\exp(\bar\n_\Theta)\cdot x_o$ is open and dense in $\cM$.
\end{corollary}

\begin{proof}
The decompositions follow from Theorem~\ref{thm:stableunstable}(i),(ii) and $\cM\cong G/P_\Theta$. By
the proof of (iii), the stabilizer of $x=wx_o$ in $\n$ is the sum of the $\g^\alpha$, $\alpha\in\Delta^+$,
with $w^{-1}\alpha\in\Delta^+\cup\Delta_\Theta$, and $\n_w$ is a complement. By Lemma~\ref{lem:productchart},
$Y\mapsto\exp(Y)\cdot x$ is a local diffeomorphism from a neighborhood of $0$ in $\n_w$ onto a
neighborhood of $x$ in $N\cdot x$. It is equivariant for the action of $e^{tX}$ by $e^{t\ad X}$ on
$\n_w$, which contracts $\n_w$ to $0$, and every point of $N\cdot x$ is pushed into any neighborhood
of $x$. Hence it is a diffeomorphism of $\n_w$ onto $N\cdot x$. For $w=\1$ we get $d(\1)=0$; the cell
$\bar N\cdot x_o$ has full dimension, hence is open, and its complement is a finite union of
submanifolds of lower dimension, so it is dense.
\end{proof}

For $\Theta=\emptyset$, $d(w)$ is the length of $w$ weighted by the multiplicities, see
\S\ref{ss:coxeter}. In the complex case all $m_\alpha=2$, so all cells are even-dimensional.

\subsection{Closure relations}\label{sec:closure}

On $\cF_\cM$ we consider the relations
\[y\leBr x\ :\iff\ N\cdot y\subeq\oline{N\cdot x},\qquad x\lSm y\ :\iff\ \cW^u_\cM(y)\cap\cW^s_\cM(x)\neq\emptyset .\]
The first is the (geometric) \emph{Bruhat order}; it is reflexive and transitive. The second
means that some orbit of $\Phi_X$ runs from $y$ to $x$. Its transitive closure, written $y\leSm x$, is
the \emph{Smale order}. By Theorem~\ref{thm:stableunstable}, $x\lSm y$ iff $\bar N\cdot y\cap N\cdot x\neq\emptyset$.

\begin{lemma}[Transversality]\label{lem:transversal}
For $x,y\in\cF_\cM$ the cells $\bar N\cdot x$ and $N\cdot y$ intersect transversally.
\end{lemma}

\begin{proof}
Let $z\in\bar N\cdot x\cap N\cdot y$. Since $MA$ fixes $y$ and normalizes $N$, $N\cdot y=\Pmin\cdot y$, so
$T_z(N\cdot y)=(\m+\aaa+\n)\cdot z$, and $T_z(\bar N\cdot x)=\bar\n\cdot z$. Together they span
$\g\cdot z=T_z\cM$.
\end{proof}

Thus special flows are Morse--Smale gradient flows. In the general theory of such flows the
transitivity of $\lSm$ follows from the $\lambda$-Lemma of Palis \cite{PdM82}. Here the linearizing
charts give a direct proof.

\begin{lemma}\label{lem:transitive}
If $x\lSm a$ and $b\lSm x$, then $b\lSm a$.
\end{lemma}

\begin{proof}
Choose $p:=\exp(B)\cdot x\in\bar N\cdot a\cap N\cdot x$ with $B\in\n$ and $q:=\exp(C)\cdot x\in\bar N\cdot x\cap N\cdot b$ with $C\in\bar\n$.
Since $e^{tX}$ fixes $a,x,b$ and normalizes $N$ and $\bar N$,
\[\exp(b_t)\cdot x=e^{tX}\cdot p\in\bar N\cdot a,\quad\exp(a_t)\cdot x=e^{-tX}\cdot q\in N\cdot b,\quad
b_t:=e^{t\ad X}B,\ a_t:=e^{-t\ad X}C,\]
and $a_t,b_t\to0$ for $t\to\infty$. Let $\psi:=\varphi_x^{-1}$ near $x$, and consider
\[\Psi(Y,Z,a',b'):=\psi\big(\exp(Z)\exp(a')\cdot x\big)-\psi\big(\exp(Y)\exp(b')\cdot x\big)\]
for $Y\in\n^-_x$, $Z\in\n^+_x$, $a'\in\bar\n$, $b'\in\n$ near $0$. Since $\Psi(Y,Z,0,0)=(-Y,Z)$, the implicit
function theorem gives, for $t$ large, $(Y,Z)$ with $\Psi(Y,Z,a_t,b_t)=0$, i.e.\
\[u:=\exp(Z)\exp(a_t)\cdot x=\exp(Y)\exp(b_t)\cdot x .\]
The first expression shows $u\in N\cdot b$, the second $u\in\bar N\cdot a$.
\end{proof}

\begin{lemma}\label{lem:broken}
Let $x,y\in\cF_\cM$ and $z\in\oline{N\cdot x}\cap N\cdot y$. Then $y\leSm x$.
\end{lemma}

\begin{proof}
Let $z_n\in N\cdot x$ with $z_n\to z$, and assume $y\neq x$. Choose open neighborhoods $U'\subeq U$ of
$y$ with $\oline{U'}\subeq U$ such that $\oline U$ contains no fixed point other than $y$, and $T$ with
$e^{tX}\cdot z\in U'$ for $t\ge T$. By continuous dependence on initial values, for every $m\ge 0$ the
points $e^{tX}\cdot z_n$ lie in $U$ for $t\in[T,T+m]$ and $n$ large. Since $e^{tX}\cdot z_n\to x\notin\oline U$,
there is a first exit time $\tau_n\ge T$ from $U$, and $\tau_n\to\infty$. A subsequence of the exit
points $p_n:=e^{\tau_nX}\cdot z_n\in\partial U$ converges to $p\in\partial U$, and $e^{-sX}\cdot p\in\oline U$ for all
$s\ge0$. So the backward limit of $p$ is $y$, i.e.\ $p\in\cW^u_\cM(y)\setminus\{y\}$. Let $y_1$ be the forward
limit of $p$. Then $y_1\lSm y$, $f_X(y_1)<f_X(y)$, and $p\in\oline{N\cdot x}$. Repeating the argument with
$(p,y_1)$ instead of $(z,y)$, the strict decrease of $f_X$ and the finiteness of $\cF_\cM$ show that
the process ends with $y_k=x$.
\end{proof}

\begin{theorem}\label{thm:closure}
\begin{enumerate}
\item[{\rm(i)}] For $x,y\in\cF_\cM$: $y\leBr x$ iff $x\lSm y$ iff $y\leSm x$.
\item[{\rm(ii)}] $\oline{N\cdot x}=\bigcup_{y\leBr x}N\cdot y$ and $\oline{\bar N\cdot x}=\bigcup_{x\leBr y}\bar N\cdot y$.
\item[{\rm(iii)}] $\leBr$ is a partial order on $\cF_\cM$.
\item[{\rm(iv)}] $\bar N\cdot y\cap N\cdot x\neq\emptyset$ iff $y\leBr x$, and then it is a submanifold of dimension
$d(x)-d(y)$, where $d(wx_o):=d(w)$.
\end{enumerate}
\end{theorem}

\begin{proof}
By Lemma~\ref{lem:transitive}, $\lSm$ is transitive, so $x\lSm y$ iff $y\leSm x$. If $x\lSm y$, pick
$q\in\bar N\cdot y\cap N\cdot x$; then $e^{-tX}\cdot q\in N\cdot x$ converges to $y$, so $y\in\oline{N\cdot x}$ and $N\cdot y\subeq\oline{N\cdot x}$,
since the closure is $N$-invariant. Conversely, $y\leBr x$ implies $y\leSm x$ by
Lemma~\ref{lem:broken}. This proves (i), and (ii) follows with
Theorem~\ref{thm:stableunstable}(i); the second formula is obtained by applying the first to
$-X$. If $x\leBr y\leBr x$, then $x\lSm y\lSm x$, which contradicts the strict monotonicity of $f_X$
unless $x=y$. Finally (iv) follows from (i), Lemma~\ref{lem:transversal} and
Corollary~\ref{cor:bruhat}.
\end{proof}

The intersections in (iv) are the real analogs of the \emph{Richardson varieties}. In
Section~\ref{ch:tits} we identify $\leBr$ with the Bruhat--Chevalley order of $W$.

\subsection{Notes on Section~\ref{ch:bruhat}}
The Bruhat decomposition goes back to Bruhat (1954) for classical groups and to Chevalley
(1955) and Harish-Chandra for semisimple groups; for real reductive groups see \cite{Wa72},
\S1.2, \cite{Kn02}, \S VII.4, and \cite{BT65}. The interpretation of Bruhat cells as stable
manifolds of gradient flows of height functions goes back to Bott and Samelson \cite{BS58},
Atiyah \cite{At82}, and in particular Duistermaat, Kolk and Varadarajan \cite{DKV83}, who
treat real flag manifolds as $R$-spaces and study the full Morse--Bott structure of height
functions. The identification of the closure order with the Smale order is from \cite{Hi26},
where it is proved with the $\lambda$-Lemma of Palis; the proofs via linearizing charts given here
avoid the stable manifold theorem and the $\lambda$-Lemma. For the general theory of
Morse--Smale flows, the stable manifold theorem and the $\lambda$-Lemma see \cite{PdM82}, Ch.~2.
In the complex case the intersections of opposite Bruhat cells are studied by Kazhdan and
Lusztig and by Deodhar \cite{De85}.
\section{The Tits system and parabolic subgroups}\label{ch:tits}

In this section we show that $(G,\Pmin,N_K(\aaa))$ is a Tits system, identify the closure order of
Bruhat cells with the Bruhat--Chevalley order of $W$, and derive the results of Borel and Tits
on parabolic subgroups of real reductive groups. The group theoretic part of the theory of
Tits systems and Coxeter groups is quoted from \cite{Bou456} and \cite{Hum90}.

\subsection{Coxeter groups}\label{sec:coxeter}

\subsubsection{Coxeter systems}\label{ss:coxeter}
A \emph{Coxeter system} $(\cW,\cS)$ is a group $\cW$ generated by a finite set $\cS$ of involutions
subject only to relations $(st)^{m(s,t)}=\1$, $m(s,t)\in\{2,3,\ldots,\infty\}$ for $s\neq t$. The
\emph{length} $\ell(w)$ is the minimal number of generators needed to write $w$; such products are
\emph{reduced expressions}. By (W2), $(W,\cS)$ with $\cS=\{s_\alpha\mid\alpha\in\Sigma\}$ is a Coxeter system,
and $\ell(w)$ is the number of \emph{reduced} roots $\alpha\in\Delta^+$ (i.e.\ $\alpha/2\notin\Delta$) with
$w^{-1}\alpha\in\Delta^-$ (\cite{Hum90}, \S1.7). Hence, for $\Theta=\emptyset$, the dimension $d(w)$ of the
Bruhat cell $N\cdot wx_o$ (Corollary~\ref{cor:bruhat}) is the length of $w$ weighted by the
multiplicities $m_\alpha+m_{2\alpha}$; for split groups $d(w)=\ell(w)$, in the complex case
$d(w)=2\ell(w)$.

For $\cI\subeq\cS$ let $\cW_\cI$ be the subgroup generated by $\cI$, and $\cW^\cI$ the set of $w$ with
$\ell(ws)>\ell(w)$ for all $s\in\cI$. Every $w\in\cW$ can be written uniquely as $w=w^\cI w_\cI$ with
$w^\cI\in\cW^\cI$, $w_\cI\in\cW_\cI$, and then $\ell(w)=\ell(w^\cI)+\ell(w_\cI)$; $w^\cI$ is the unique element
of minimal length in $w\cW_\cI$ (\cite{Hum90}, \S1.10). For $\Theta\subeq\Sigma$ we write $W^\Theta$ for $\cW^\cI$
with $\cI=\{s_\alpha\mid\alpha\in\Theta\}$.

\subsubsection{The Bruhat--Chevalley order}\label{ss:BCorder}
The \emph{Bruhat--Chevalley order} $\le$ on $\cW$ is the partial order generated by $w<wt$ for
reflections $t$ (conjugates of elements of $\cS$) with $\ell(w)<\ell(wt)$. It has the
\emph{subword property} (\cite{Hum90}, \S\S5.9--5.10): if $w=s_1\cdots s_k$ is reduced, then $v\le w$ iff $v$
is the product of a subexpression $s_{j_1}\cdots s_{j_m}$, $j_1<\ldots<j_m$, which may be chosen
reduced. On $\cW/\cW_\cI$ one puts $v\cW_\cI\le w\cW_\cI$ iff $v^\cI\le w^\cI$.

\subsection{Tits systems}\label{sec:titsdef}

\begin{definition}
A \emph{Tits system} is a quadruple $(\cG,\cB,\tilde N,\cS)$ of a group $\cG$, subgroups $\cB$, $\tilde N$
generating $\cG$, and a subset $\cS\subeq\tilde N/(\cB\cap\tilde N)$ such that:
\begin{enumerate}
\item[(T1)] $T:=\cB\cap\tilde N$ is normal in $\tilde N$;
\item[(T2)] $\cS$ consists of involutions and generates $\cW:=\tilde N/T$;
\item[(T3)] $s\cB w\subeq\cB w\cB\cup\cB sw\cB$ for $s\in\cS$, $w\in\cW$;
\item[(T4)] $s\cB s\not\subeq\cB$ for $s\in\cS$.
\end{enumerate}
\end{definition}

We use the following consequences (\cite{Bou456}, Ch.~IV, \S2):
\begin{enumerate}
\item[(B1)] $(\cW,\cS)$ is a Coxeter system, and $\cG=\bigsqcup_{w\in\cW}\cB w\cB$.
\item[(B2)] For $\cI\subeq\cS$, $\cP_\cI:=\bigcup_{w\in\cW_\cI}\cB w\cB$ is a subgroup, and every subgroup of $\cG$
containing $\cB$ is of this form for a unique $\cI$.
\item[(B3)] For $\cI,\cJ\subeq\cS$, the map $\cW_\cJ w\cW_\cI\mapsto\cP_\cJ w\cP_\cI$ is a bijection from
$\cW_\cJ\backslash\cW/\cW_\cI$ onto $\cP_\cJ\backslash\cG/\cP_\cI$.
\item[(B4)] If $\ell(w_1\cdots w_k)=\ell(w_1)+\ldots+\ell(w_k)$, then $C(w_1\cdots w_k)=C(w_1)\cdots C(w_k)$, where
$C(w):=\cB w\cB$.
\end{enumerate}

\subsection{The Tits system of $G$}\label{sec:titsG}

Let $G\subeq\GL(V)$ be a $\vartheta$-invariant linear group. We write $B:=\Pmin=MAN$ and $\cS:=\{s_\alpha\mid\alpha\in\Sigma\}$.
For $w\in W$ we write $BwB$ for $BnB$, where $n\in N_K(\aaa)$ represents $w$; this does not depend on
the choice of $n$, since $M\subeq B$.

\begin{lemma}\label{lem:PThetaBruhat}
\begin{enumerate}
\item[{\rm(i)}] $G=\bigsqcup_{w\in W}BwB$; in particular, $B$ and $N_K(\aaa)$ generate $G$.
\item[{\rm(ii)}] For $\Theta\subeq\Sigma$ we have $P_\Theta=\bigsqcup_{w\in W_\Theta}BwB$. In particular
$P_{\{\alpha\}}=B\cup Bs_\alpha B$ for $\alpha\in\Sigma$.
\end{enumerate}
\end{lemma}

\begin{proof}
(i) By Proposition~\ref{prop:pluckerreal}, $G/\Pmin$ is a flag manifold, so Corollary~\ref{cor:bruhat}
with $\Theta=\emptyset$ gives $G=\bigsqcup_{w\in W}NwB$. Since representatives of $w$ normalize $MA$,
we have $BwB=NMAwB=NwB$.

(ii) Since $B\subeq P_\Theta$, the group $P_\Theta$ is the union of the double cosets $BwB$ it meets, and $BwB$
meets $P_\Theta$ iff a representative of $w$ lies in $P_\Theta$. By Proposition~\ref{prop:ptheta}(v), this is
the case iff $w\in W_\Theta$. For $\Theta=\{\alpha\}$ we have $W_\Theta=\{\1,s_\alpha\}$.
\end{proof}

\begin{theorem}\label{thm:titsG}
$(G,\Pmin,N_K(\aaa),\cS)$ is a Tits system with Weyl group $W$. For $\Theta\subeq\Sigma$ the subgroup
$\cP_\cI$, $\cI=\{s_\alpha\mid\alpha\in\Theta\}$, is $P_\Theta$.
\end{theorem}

\begin{proof}
By Lemma~\ref{lem:PThetaBruhat}(i), $B$ and $N_K(\aaa)$ generate $G$.

(T1), (T2): $B\cap N_K(\aaa)=K\cap B\cap N_K(\aaa)=M$ (\S\ref{ss:Pmin}) is normal in $N_K(\aaa)$, and
$N_K(\aaa)/M=W$ is generated by the involutions in $\cS$ by (W2).

(T4): If $sBs\subeq B$ for $s=s_\alpha$, a representative of $s$ normalizes $B$ and hence
$\p_\emptyset$, so $s\in W_\emptyset=\{\1\}$ by Proposition~\ref{prop:ptheta}(iv), a contradiction.

(T3): Let $s=s_\alpha$, $\alpha\in\Sigma$. Put $\n_\alpha:=\g^\alpha\oplus\g^{2\alpha}$ and
$\n^\alpha:=\bigoplus_{\beta\in\Delta^+\setminus\{\alpha,2\alpha\}}\g^\beta$. Then $\n^\alpha$ is an ideal of $\n$ and $\n_\alpha$ is a subalgebra, so $N^\alpha:=\exp\n^\alpha$ is a normal subgroup
of $N$ and $N_\alpha:=\exp\n_\alpha$ is a subgroup. The subgroup $N^\alpha N_\alpha$ is the image of the
semidirect product $N^\alpha\rtimes N_\alpha$ under a homomorphism with bijective differential, so it is
open in the connected group $N$; hence $N=N^\alpha N_\alpha$. By (W3), $s$ permutes
$\Delta^+\setminus\{\alpha,2\alpha\}$, so a representative of $s$ normalizes $MAN^\alpha$. Hence
\[sBw=s(MAN^\alpha)N_\alpha w\subeq B\,sN_\alpha w .\]
\emph{Case $w^{-1}\alpha\in\Delta^+$.} Then $w^{-1}N_\alpha w=\exp(\Ad(w^{-1})\n_\alpha)\subeq N$, so
$sBw\subeq Bsw(w^{-1}N_\alpha w)\subeq BswB$.
\emph{Case $w^{-1}\alpha\in\Delta^-$.} Put $w':=sw$. Then $w'^{-1}\alpha=-w^{-1}\alpha\in\Delta^+$. Since a
representative of $s$ lies in $P_{\{\alpha\}}$ (Proposition~\ref{prop:ptheta}(v)), we have
$sBs\subeq P_{\{\alpha\}}=B\cup BsB$ by Lemma~\ref{lem:PThetaBruhat}(ii). Using the first case for $w'$,
\[sBw=sBsw'\subeq(B\cup BsB)w'\subeq Bw'B\cup B(sBw')\subeq BswB\cup BwB .\]

Finally, $P_\Theta=\cP_\cI$ by Lemma~\ref{lem:PThetaBruhat}(ii).
\end{proof}

\begin{proposition}[Condition (OD)]\label{prop:OD}
For $\alpha\in\Sigma$ the double coset $Bs_\alpha B$ is open and dense in $P_{\{\alpha\}}=B\cup Bs_\alpha B$.
\end{proposition}

\begin{proof}
Realize $G/\Pmin$ as a flag manifold with base point $x_o$. The orbit $P_{\{\alpha\}}\cdot x_o\cong
P_{\{\alpha\}}/\Pmin$ is a compact submanifold of dimension $m_\alpha+m_{2\alpha}\ge1$. It is the disjoint union of
$\{x_o\}$ and $Bs_\alpha B\cdot x_o=N\cdot s_\alpha x_o$, which has the same dimension $d(s_\alpha)=m_\alpha+m_{2\alpha}$. So
the latter is open and dense. Taking preimages under the open map $P_{\{\alpha\}}\to P_{\{\alpha\}}/\Pmin$
gives the claim.
\end{proof}

In fact $P_{\{\alpha\}}/\Pmin$ is a sphere of dimension $m_\alpha+m_{2\alpha}$, and the special flow on it is the
north--south flow with poles $x_o$ and $s_\alpha x_o$ (Example~\ref{ex:rankone}).

\subsection{Closures of Bruhat cells}\label{sec:BC}

The following arguments use only the axioms of a Tits system, the compactness of $G/B$, the
closedness of the $P_\cI$, and (OD).

\begin{lemma}\label{lem:closed}
Let $\cI\subeq\cJ$ and $X\subeq G$ with $XP_\cI$ closed. Then $XP_\cJ$ is closed.
\end{lemma}

\begin{proof}
The image of $X$ in $G/P_\cI$ is closed, hence compact; its image in $G/P_\cJ$ is compact, hence closed,
and $XP_\cJ$ is its preimage.
\end{proof}

\begin{proposition}\label{prop:closureC}
For $w\in W$ we have $\oline{BwB}=\bigsqcup_{v\le w}BvB$. For $w\in W^\Theta$,
$\oline{BwP_\Theta}=\bigsqcup_{v\in W^\Theta,\ v\le w}BvP_\Theta$.
\end{proposition}

\begin{proof}
Let $w=s_1\cdots s_k$ be reduced. By (B4), (OD) and continuity of multiplication,
\[\oline{BwB}=\oline{\textstyle\prod_jBs_jB}\supeq\textstyle\prod_j\oline{Bs_jB}=\prod_jP_{\{s_j\}}\supeq BwB .\]
The product $\prod_jP_{\{s_j\}}$ is closed by Lemma~\ref{lem:closed} and induction, so it equals
$\oline{BwB}$. Expanding the product and using (T3) and (B4), it is the union of the $BuB$ with $u$ a
product of a subexpression of $s_1\cdots s_k$, i.e.\ by the subword property, with $u\le w$. For the
second statement note that $BwP_\Theta=\bigcup_{u\in W_\Theta}BwuB$ for $w\in W^\Theta$ by (B4), take closures,
and use that every $v\le wu$ can be written as $v=v_1v_2$ with $v_1\le w$, $v_2\in W_\Theta$, by the
subword property applied to a reduced expression of $wu$ beginning with one of $w$; then
$BvB\subeq Bv_1^\cI P_\Theta$ with $v_1^\cI\le v_1\le w$.
\end{proof}

\begin{theorem}\label{thm:bruhatorder}
Let $\cM=G\cdot x_o$ be a flag manifold with $G_{x_o}=P_\Theta$. For $v,w\in W^\Theta$,
\[N\cdot vx_o\subeq\oline{N\cdot wx_o}\iff v\le w .\]
So the geometric Bruhat order on $\cF_\cM$ and the Smale order of special flows
(Theorem~\ref{thm:closure}) are the Bruhat--Chevalley order on $W^\Theta\cong W/W_\Theta$.
\end{theorem}

\begin{proof}
Since $MA$ fixes $x_o$ and is normalized by $N_K(\aaa)$, $BwP_\Theta\cdot x_o=N\cdot wx_o$. Apply
Proposition~\ref{prop:closureC} and the open map $G\to G/P_\Theta\cong\cM$.
\end{proof}

\subsection{Parabolic subgroups}\label{sec:parabolic}

\begin{lemma}\label{lem:uniquefixed}
Let $\cM=G\cdot x_o$ with $G_{x_o}=P_\Theta$. Then $x_o$ is the only $N$-fixed point in $\cM$. More generally,
for $g\in G$ the point $g\cdot x_o$ is the only fixed point of $g\Pmin g^{-1}$ in $\cM$.
\end{lemma}

\begin{proof}
An $N$-fixed point $y$ lies in some cell $N\cdot wx_o$, and then $N\cdot wx_o=\{y\}$, i.e.\ $y=wx_o$ and
$\cW^s_\cM(y)=\{y\}$ for a special flow. By Theorem~\ref{thm:stableunstable} and
Corollary~\ref{cor:bruhat}, $\cW^u_\cM(y)=\bar N\cdot y$ then has full dimension, so it is open, like
$\bar N\cdot x_o$. Both are dense, since their complements are finite unions of lower-dimensional
cells. Two dense open sets meet, but unstable sets of distinct fixed points are disjoint. Hence
$y=x_o$. The second statement follows by conjugation.
\end{proof}

\begin{theorem}[Borel--Tits]\label{thm:boreltits}
Let $G\subeq\GL(V)$ be a $\vartheta$-invariant linear group.
\begin{enumerate}
\item[{\rm(i)}] The subgroups of $G$ containing $\Pmin$ are exactly the $2^{|\Sigma|}$ groups $P_\Theta$,
$\Theta\subeq\Sigma$. They are closed, pairwise distinct, and $P_\Theta\subeq P_{\Theta'}$ iff $\Theta\subeq\Theta'$.
\item[{\rm(ii)}] For a subgroup $Q\subeq G$ the following are equivalent: $Q$ is parabolic, i.e.\
conjugate to some $P_\Theta$; $Q$ contains a conjugate of $\Pmin$; $Q$ is the stabilizer of a point of
a flag manifold of $G$ in some faithful projective realization. The set $\Theta$ is uniquely
determined by $Q$, i.e.\ $P_\Theta$ and $P_{\Theta'}$ are conjugate only if $\Theta=\Theta'$.
\item[{\rm(iii)}] Parabolic subgroups are self-normalizing: $N_G(Q)=Q$. If $gP_\Theta g^{-1}\subeq P_{\Theta'}$, then
$\Theta\subeq\Theta'$ and $g\in P_{\Theta'}$.
\item[{\rm(iv)}] The minimal parabolic subgroups are the conjugates of $\Pmin$; they are all
conjugate, also under $K$. Any two minimal parabolic subgroups contain a common conjugate
of $MA$.
\item[{\rm(v)}] $G=KP_\Theta$, $K\cap P_\Theta=M(K\cap P_\Theta)_o$, and $G/P_\Theta\cong K/(K\cap P_\Theta)$.
\item[{\rm(vi)}] $P_{\Theta'}\backslash G/P_\Theta\cong W_{\Theta'}\backslash W/W_\Theta$. Equivalently, the $G$-orbits on
$G/P_{\Theta'}\times G/P_\Theta$ are finite in number and parametrized by $W_{\Theta'}\backslash W/W_\Theta$
(\emph{relative position}).
\end{enumerate}
\end{theorem}

\begin{proof}
(i) By Theorem~\ref{thm:titsG} and (B2), every subgroup containing $B=\Pmin$ is some $P_\Theta$.
They are closed and distinct by Proposition~\ref{prop:ptheta}(iii). The inclusion statement
follows from $P_\Theta=\bigcup_{w\in W_\Theta}BwB$ and the fact that $W_\Theta\subeq W_{\Theta'}$ iff $\Theta\subeq\Theta'$ for
the Coxeter system $(W,\cS)$ (\cite{Hum90}, \S5.5).

(ii) A conjugate $gP_\Theta g^{-1}$ contains $g\Pmin g^{-1}$, and it is the stabilizer of $g\cdot x_o$ in the
realization of Proposition~\ref{prop:pluckerreal}. Conversely, a stabilizer of a point $g\cdot x_o$ of a
flag manifold with $G_{x_o}=P_\Theta$ (Theorem~\ref{thm:basic}) is $gP_\Theta g^{-1}$. If $Q\supeq g\Pmin g^{-1}$, then
$g^{-1}Qg$ contains $\Pmin$, so it is a $P_\Theta$ by (i). For uniqueness, let $gP_\Theta g^{-1}=P_{\Theta'}$. Then $\Pmin\subeq
gP_\Theta g^{-1}$ fixes $g\cdot x_o$ in a realization $\cM$ of $G/P_\Theta$, so $g\cdot x_o=x_o$ by
Lemma~\ref{lem:uniquefixed}. Hence $g\in P_\Theta$ and $P_{\Theta'}=P_\Theta$, i.e.\ $\Theta=\Theta'$.

(iii) $N_G(P_\Theta)$ normalizes $\Lie(P_\Theta)=\p_\Theta$, so $N_G(P_\Theta)\subeq N_G(\p_\Theta)=P_\Theta$. If
$gP_\Theta g^{-1}\subeq P_{\Theta'}$, then $\Pmin\subeq P_{\Theta'}$ and $g\Pmin g^{-1}\subeq P_{\Theta'}$ both fix the base point
$x_o'$ of a realization of $G/P_{\Theta'}$. So $g\Pmin g^{-1}$ fixes $x_o'$ and $g^{-1}\cdot x_o'$ is fixed by
$\Pmin$; by Lemma~\ref{lem:uniquefixed}, $g^{-1}\cdot x_o'=x_o'$, i.e.\ $g\in P_{\Theta'}$. Then $P_\Theta\subeq P_{\Theta'}$, so
$\Theta\subeq\Theta'$ by (i).

(iv) A parabolic subgroup contains a conjugate of $\Pmin$, which is parabolic; so the minimal
ones are the conjugates of $\Pmin$. Since $G=K\Pmin$, they are conjugate under $K$. For
$g=bnb'$ with $b,b'\in B$, $n\in N_K(\aaa)$ (Bruhat decomposition), both $\Pmin$ and
$g\Pmin g^{-1}=bn\Pmin n^{-1}b^{-1}$ contain $bMAb^{-1}=bnMAn^{-1}b^{-1}$.

(v) $G=KP_\Theta$ follows from Theorem~\ref{thm:iwasawa}, and $G/P_\Theta\cong K/(K\cap P_\Theta)$ from
Theorem~\ref{thm:basic}(iv). The proof of Proposition~\ref{prop:ptheta}(v) shows that every
$k\in K\cap P_\Theta$ lies in $M(K\cap P_\Theta)_o$, since the elements $h$ and the representatives of
$W_\Theta$ used there lie in the connected group generated by $\exp(\fl_\Theta\cap\k)$. (vi) is (B3).
\end{proof}

\begin{remark}[Langlands decomposition and fibrations]\label{rem:langlands}
Let $\aaa_\Theta:=\{H\in\aaa\mid \forall\alpha\in\Theta:\ \alpha(H)=0\}$, $A_\Theta:=\exp\aaa_\Theta$,
$\n_\Theta:=\theta\bar\n_\Theta$ and $N_\Theta:=\exp\n_\Theta$. Then $L_\Theta:=P_\Theta\cap\vartheta(P_\Theta)=Z_G(\aaa_\Theta)$, $N_\Theta$ is
a normal subgroup of $P_\Theta$, and $P_\Theta=L_\Theta N_\Theta=M_\Theta A_\Theta N_\Theta$ with a reductive group $M_\Theta$
(\emph{Langlands decomposition}; \cite{Kn02}, \S VII.7; \cite{Wa72}, \S1.2). The projection
$G/\Pmin\to G/P_\Theta$ is a fiber bundle whose fiber $P_\Theta/\Pmin\cong L_\Theta/(L_\Theta\cap\Pmin)$ is a full flag
manifold of $L_\Theta$. For $\Theta=\{\alpha\}$ the fiber is the sphere of dimension $m_\alpha+m_{2\alpha}$.
\end{remark}

\subsection{Notes on Section~\ref{ch:tits}}
Tits systems ($BN$-pairs) were introduced by Tits; the standard reference is \cite{Bou456},
Ch.~IV, \S2, and for Coxeter groups \cite{Hum90} and \cite{Bou456}, Ch.~IV--VI. For reductive
groups over arbitrary fields, the Tits system, the conjugacy of minimal parabolic subgroups,
and the classification of parabolic subgroups containing a given minimal one are due to Borel
and Tits \cite{BT65}. For real reductive groups these results can be found in
\cite{Wa72}, \S1.2, and \cite{Kn02}, \S\S VII.4 and VII.7; there the axiom (T3) is proved by a
rank one computation, as above. For algebraic groups the Bruhat decomposition is in \cite{Bo91}, \S14, and \cite{Hu75}, \S28, and the
closure relations of Proposition~\ref{prop:closureC} are classical; there the condition (OD) is
derived from algebraic geometry, while here it comes from the dimension count for Bruhat
cells. Lemma~\ref{lem:uniquefixed} and its use in Theorem~\ref{thm:boreltits} replace
the algebraic arguments of \cite{BT65} by the dynamics of special flows. In \cite{BT65},
parabolic subgroups are defined as algebraic subgroups $Q$ with $G/Q$ complete; the
equivalence with Definition~\ref{def:flag} is discussed in Section~\ref{ch:outlook}.
\section{Examples}\label{ch:examples}

We illustrate the results of Sections~\ref{ch:flag}--\ref{ch:tits}. For $\SL(n,\K)$ we use the data of
\S\ref{ss:examples}(a): $\Delta^+=\{\eps_j-\eps_k\mid j<k\}$, $N$ is the upper triangular unipotent group,
$W=S_n$ acts by permuting coordinates, and $X=\mathrm{diag}(x_1,\ldots,x_n)$ with $x_1<\ldots<x_n$,
$\sum x_j=0$, is special for every realization in which the weights are separated.

\subsection{Real rank one}\label{sec:rankone}

\begin{example}\label{ex:rankone}
If $\dim\aaa=1$, then $\Delta\subeq\{\pm\alpha,\pm2\alpha\}$, $W=\{\1,s\}$, and the only flag manifold besides a
point is $G/\Pmin$. By Corollary~\ref{cor:bruhat} it is the union of the fixed point $x_o$ and the cell
$N\cdot sx_o\cong\R^{m_\alpha+m_{2\alpha}}$, so it is a sphere $S^{m_\alpha+m_{2\alpha}}$, the one-point
compactification of $N$. The special flow is the north--south flow from the source $x_o$ to the
sink $sx_o$. For $\SO(n,1)_o$ one obtains the sphere $S^{n-1}$ of null lines in $\R^{n+1}$, the
boundary of real hyperbolic space; for $\SU(n,1)$, $\Sp(n,1)$ and $F_{4(-20)}$ the spheres
$S^{2n-1}$, $S^{4n-1}$ and $S^{15}$. For $\SL(2,\K)$ the flag manifold is $\Proj(\K^2)$, a circle or
the Riemann sphere.
\end{example}

\subsection{Projective spaces and Grassmannians}\label{sec:grass}

\subsubsection{Projective space}
Let $G=\SL(n,\K)$ act on $\K^n$. The point $x_o=[e_1]$ is a highest weight point of weight $\eps_1$, so
$\Theta=\{\alpha_2,\ldots,\alpha_{n-1}\}$, $W/W_\Theta\cong\{1,\ldots,n\}$, and $\cF_\cM=\{[e_1],\ldots,[e_n]\}$. The cell
$N\cdot[e_j]=\{[e_j+\sum_{i<j}c_ie_i]\}$ has real dimension $(j-1)\dim_\R\K$, and its closure is
$\Proj(\K^j)$. So the Bruhat decomposition is the decomposition of $\Proj(\K^n)$ into affine pieces
$\K^0\sqcup\K^1\sqcup\ldots\sqcup\K^{n-1}$, and the Bruhat order is the linear order of $\{1,\ldots,n\}$.

\subsubsection{Grassmannians}\label{ss:schubert}
For $\cM=\cG(k,\K^n)$, realized by $[e_1\wedge\ldots\wedge e_k]$, the fixed points are the coordinate
subspaces $E_I:=\Span\{e_i\mid i\in I\}$, $I\subeq\{1,\ldots,n\}$ with $|I|=k$. Writing
$I=\{i_1<\ldots<i_k\}$, the cell $N\cdot E_I$ consists of the subspaces $E$ with
$\dim(E\cap\K^j)=|I\cap\{1,\ldots,j\}|$ for all $j$; these are the classical \emph{Schubert cells}.
Their dimension is $\dim_\R\K\cdot\sum_r(i_r-r)$, and $E_J\leBr E_I$ iff $j_r\le i_r$ for all $r$. In terms of
Young diagrams in a $k\times(n-k)$ box, the Bruhat order is containment and the dimension is
$\dim_\R\K$ times the number of boxes. By Theorem~\ref{thm:bruhatorder} this is the
Bruhat--Chevalley order on $W^\Theta$, $\Theta=\Sigma\setminus\{\alpha_k\}$.

\subsubsection{Lagrangian Grassmannians}\label{ss:LagGrass}
Let $\K^{2n}$ have the basis $e_1,\ldots,e_n,f_1,\ldots,f_n$, which we take to be orthonormal, and the
symplectic form $\Omega$ with $\Omega(e_i,f_j)=\delta_{ij}$ and $\Omega(e_i,e_j)=\Omega(f_i,f_j)=0$ (bilinear also for
$\K=\C$). The group $G=\Sp(2n,\K)$ is a $\vartheta$-invariant linear group. As Cartan subspace we take
the real diagonal matrices $H=\mathrm{diag}(h_1,\ldots,h_n,-h_1,\ldots,-h_n)$, and we put
$\eps_i(H):=h_i$. The weights of $\K^{2n}$ are $\pm\eps_i$, with weight vectors $e_i$ and $f_i$, and the
restricted roots form the root system of type $C_n$,
\[\Delta=\{\pm\eps_i\pm\eps_j\mid i<j\}\cup\{\pm2\eps_i\},\qquad m_\alpha=\dim_\R\K\text{ for all }\alpha .\]
We choose $\Delta^+=\{\eps_i-\eps_j,\eps_i+\eps_j\mid i<j\}\cup\{2\eps_i\}$, so that
$\Sigma=\{\alpha_1,\ldots,\alpha_n\}$ with $\alpha_j=\eps_j-\eps_{j+1}$ for $j<n$ and $\alpha_n=2\eps_n$. In the ordered
basis $e_1,\ldots,e_n,f_n,\ldots,f_1$ the algebra $\n$ consists of strictly upper triangular
matrices; in particular $\Pmin$ preserves $E:=\Span\{e_1,\ldots,e_n\}$. Hence
\[x_o:=[e_1\wedge\ldots\wedge e_n]\in\Proj\big(\textstyle\bigwedge^n\K^{2n}\big)\]
is a highest weight point of weight $\eps_1+\ldots+\eps_n$, which is orthogonal to $\alpha_1,\ldots,\alpha_{n-1}$ but
not to $\alpha_n$. By Theorem~\ref{thm:basic}, $G\cdot x_o$ is the Pl\"ucker image of the
Lagrangian Grassmannian $\cL(\K^{2n},\Omega)=G\cdot E\cong G/P_{\Sigma\setminus\{\alpha_n\}}$, of real dimension
$\dim_\R\K\cdot\frac{n(n+1)}{2}$; the roots in $\Delta^+\setminus\Delta_\Theta$ are the $\eps_i+\eps_j$, $i<j$, and the
$2\eps_i$. The big cell $\bar N\cdot x_o$ consists of the graphs $\{v+Sv\mid v\in E\}$ of the linear maps
$S\colon E\to F:=\Span\{f_1,\ldots,f_n\}$ whose matrix is symmetric, i.e.\ of the Lagrangian subspaces
transversal to $F$.

The Weyl group $W$ is the group of signed permutations of $\eps_1,\ldots,\eps_n$, and $W_\Theta\cong S_n$
consists of the permutations. So there are $2^n$ fixed points of $A$, the coordinate Lagrangian
subspaces
\[L_I:=\Span\{e_i\mid i\notin I\}\oplus\Span\{f_i\mid i\in I\},\qquad I\subeq\{1,\ldots,n\} .\]
If $w\in W$ changes the signs of the $\eps_i$ with $i\in I$, then $L_I=wx_o$, and the positive roots
$\alpha$ with $w^{-1}\alpha\in\Delta^-\setminus\Delta_\Theta$ are the following: for each $i\in I$ the root $2\eps_i$, and
for each $j>i$ the root $\eps_i+\eps_j$ if $j\in I$, resp.\ $\eps_i-\eps_j$ if $j\notin I$. By
Corollary~\ref{cor:bruhat} the Bruhat cell of $L_I$ has dimension
\[\dim N\cdot L_I=\dim_\R\K\cdot|\lambda_I|,\qquad\lambda_I:=(n+1-i)_{i\in I}\ \text{(in decreasing order)},\]
where $|\lambda_I|$ is the sum of the parts of the strict partition $\lambda_I$. Strict partitions with parts
$\le n$ correspond to shifted Young diagrams in the staircase of size $n$. One checks that the
Bruhat--Chevalley order on $W^\Theta$ (Theorem~\ref{thm:bruhatorder}) corresponds to containment
of shifted diagrams: $L_J\leBr L_I$ iff $\lambda_J\subeq\lambda_I$, i.e.\ iff $\lambda_J$ has at most as many
parts as $\lambda_I$ and its $r$-th part is at most the $r$-th part of $\lambda_I$ for all $r$ (cf.\
\cite{BB05}, Ch.~8). For $n=1$ we recover $\cL(\K^2)=\Proj(\K^2)$.

\subsection{Full flags in $\K^3$}\label{sec:A2}

\subsubsection{Cells and their closures}
Let $G=\SL(3,\K)$ and $\cM=\cF(\K^3)$, realized as in \S\ref{ss:segre}, with base point the standard flag
$x_o$. For $\sigma\in S_3$ let $p_\sigma:=(\K e_{\sigma(1)}\subset\K e_{\sigma(1)}+\K e_{\sigma(2)})$, so $p_{123}=x_o$. The
cell $N\cdot p_\sigma$ has dimension $d\cdot\ell(\sigma)$ with $d=\dim_\R\K$, where $\ell(\sigma)$ is the number of
inversions. With $L_0:=\K e_1$, $H_0:=\K e_1+\K e_2$, the closures of the cells of dimension $d$ and
$2d$ are the Schubert varieties
\begin{align*}
C_a&:=\oline{N\cdot p_{132}}=\{(L_0,P)\mid L_0\subset P\},&
C_b&:=\oline{N\cdot p_{213}}=\{(L,H_0)\mid L\subset H_0\},\\
D_1&:=\oline{N\cdot p_{231}}=\{(L,P)\mid L\subset H_0\},&
D_2&:=\oline{N\cdot p_{312}}=\{(L,P)\mid L_0\subset P\}.
\end{align*}
The Bruhat order on $S_3$ is
\begin{center}
\begin{tikzpicture}[scale=1.1]
\node (e) at (0,0) {$123$};
\node (s1) at (-1.2,1) {$213$};
\node (s2) at (1.2,1) {$132$};
\node (s12) at (-1.2,2) {$231$};
\node (s21) at (1.2,2) {$312$};
\node (w0) at (0,3) {$321$};
\draw (e)--(s1) (e)--(s2) (s1)--(s12) (s1)--(s21) (s2)--(s12) (s2)--(s21) (s12)--(w0) (s21)--(w0);
\end{tikzpicture}
\end{center}
in accordance with $C_a\cup C_b\subeq D_1\cap D_2$. The same picture describes the full flag manifolds of
$\SL(3,\Hq)=\SU^*(6)$ and $E_{6(-26)}$, whose restricted root systems are of type $A_2$ with
multiplicities $4$ and $8$; only the cell dimensions $d\ell(\sigma)$ change.

\subsection{Homology}\label{sec:homology}

The Bruhat cells form a CW decomposition of $\cM$ (\cite{DKV83}; \cite{Ko95}), and the cellular
chain complex is the Morse complex of the height function $f_X$. In the complex case all cells
are even-dimensional, so the boundary maps vanish, and $H_*(\cM;\Z)$ is free with Poincar\'e
polynomial $\sum_{w\in W^\Theta}t^{2\ell(w)}$. In the real case the incidence numbers are $0$ or $\pm2$
\cite{Ko95}, \cite{RSM19}. The simplest example:

\begin{proposition}\label{prop:klein}
For $\cM=\cF(\R^3)$ the cellular boundary operator over $\Z$ is, up to signs,
$\partial[D_1]=\pm2[C_a]$, $\partial[D_2]=\pm2[C_b]$, and zero on the other cells. Hence
$H_*(\cM;\Z)=\Z,(\Z/2)^2,0,\Z$ in degrees $0,1,2,3$.
\end{proposition}

\begin{proof}
$(L,P)\mapsto L$ exhibits $D_1$ as the bundle $\Proj(\R^3/L)\to\Proj(H_0)\cong S^1$. Since
$\R^3/L\cong(H_0/L)\oplus\R^3/H_0$ and $H_0/L$ is the M\"obius bundle over $\Proj(H_0)$, $D_1$ is a Klein
bottle with fiber $C_a$ over $L_0$ and with section $C_b$. Its $2$-cell is attached along
$bab^{-1}a$, so its boundary is $\pm2[C_a]$. Similarly $D_2$ is a Klein bottle with boundary
$\pm2[C_b]$. The $1$-cells are circles. Finally $\cM=\SO(3)/M$ with $M\cong(\Z/2)^2$ is the quotient of
$S^3=\SU(2)$ by the quaternion group $Q_8$, hence orientable, so the top cell has boundary $0$.
\end{proof}

So the Bruhat orders of $\cF(\R^3)$ and $\cF(\C^3)$ coincide, but their integral homology differs.
Over $\Z/2$ all boundary maps vanish, and the height functions are $\Z/2$-perfect, as shown in
general in \cite{DKV83}.

\subsection{Highest weights for complex groups}\label{sec:complexhw}

Let $G$ be a complex semisimple $\vartheta$-invariant linear group. For a dominant integral weight
$\lambda=\sum_{\alpha\in\Sigma}n_\alpha\omega_\alpha$ ($\omega_\alpha$ the fundamental weights) of an irreducible holomorphic
representation $V_\lambda$ of $G$, a highest weight vector spans a highest weight point, and by
Theorem~\ref{thm:basic}(iii) its orbit is $G/P_\Theta$ with
\[\Theta=\{\alpha\in\Sigma\mid n_\alpha=0\},\]
the complement of the support of $\lambda$ (\cite{HN12}, \S7.3; \cite{FH91}, Lecture~23). For real groups
Theorem~\ref{thm:basic}(iii) gives the analogous statement for restricted weights, and
Proposition~\ref{prop:pluckerreal} and Remark~\ref{rem:GGKW} provide realizations for every $\Theta$.

\subsection{Notes on Section~\ref{ch:examples}}
Schubert cells in Grassmannians are classical; see \cite{FH91} and \cite{Harris}. The integral
homology of real flag manifolds was computed by Kocherlakota \cite{Ko95} with Morse theory, and
Rabelo and San Martin \cite{RSM19} gave a formula for the incidence numbers in terms of root
data. The rank one flag manifolds are the boundaries of the rank one symmetric spaces.
The relation between highest weights and parabolic subgroups for complex
groups is part of the Borel--Weil theorem; see \cite{FH91}, Lecture~23.
\section{Outlook}\label{ch:outlook}

We indicate how the material of these notes relates to other theories in which flag manifolds
play a central role. No proofs are given.

\subsection{Tits systems and buildings}\label{sec:buildings}

A Tits system $(\cG,\cB,\tilde N,\cS)$ with finite Weyl group determines a \emph{spherical building}
$\Delta(\cG,\cB)$: its simplices are the parabolic subgroups (the conjugates of the $\cP_\cI$), ordered by
reverse inclusion, its chambers (maximal simplices) correspond to the points of $\cG/\cB$, and its
apartments to the conjugates of $\tilde N$, or, in our situation, of $MA$ (\cite{AB08}, Ch.~6;
\cite{Ti74}). For a $\vartheta$-invariant linear group $G$ the building is assembled from all flag
manifolds of $G$ at once: a simplex of type $\Sigma\setminus\Theta$ is a point of $G/P_\Theta$, and two chambers
$x,y\in G/\Pmin$ are in relative position $w\in W$ iff $(x,y)$ lies in the $G$-orbit of $(x_o,wx_o)$
(Theorem~\ref{thm:boreltits}(vi)). The apartment containing the chambers $wx_o$, $w\in W$, is the
fixed point set of $A$ in the building, i.e.\ the set of fixed points of a special flow.
Theorem~\ref{thm:boreltits}(iv) is the building axiom that any two chambers lie in a common
apartment.

The Bruhat order and the Bruhat cells have analogs for \emph{affine} Tits systems, where $\cB$ is
an Iwahori subgroup of a reductive group over a non-archimedean local field. The resulting
Bruhat--Tits buildings \cite{BrT72} are the basic geometric objects of the theory of
representations of $p$-adic groups. Real flag manifolds appear in this picture as the spherical
buildings at infinity of the Riemannian symmetric spaces $G/K$, which are the archimedean
analogs of Bruhat--Tits buildings.

\subsection{Real points of algebraic flag varieties}\label{sec:realpointsoutlook}

Let $\mathbf G$ be a connected reductive algebraic group defined over $\R$. A closed subgroup
$\mathbf P\subeq\mathbf G$ is \emph{parabolic} if $\mathbf G/\mathbf P$ is a projective variety, and this holds iff
$\mathbf P$ contains a Borel subgroup (\cite{Bo91}, \S11.2). Borel and Tits \cite{BT65} develop the
structure theory of $\mathbf G(k)$ for an arbitrary field $k$ in terms of parabolic $k$-subgroups: the
minimal parabolic $k$-subgroups are conjugate under $\mathbf G(k)$, the maximal $k$-split tori are
conjugate, the relative root system ${}_k\Phi$ and relative Weyl group ${}_kW$ are defined, and
$(\mathbf G(k),\mathbf P(k),N(k),\cS)$ is a Tits system. For $k=\R$ and $G=\mathbf G(\R)_o$ (or $\mathbf G(\R)$),
\begin{itemize}
\item a maximal $\R$-split torus corresponds to a Cartan subspace $\aaa$, ${}_\R\Phi$ to the restricted root
system $\Delta$, and ${}_\R W$ to $W=N_K(\aaa)/M$;
\item a minimal parabolic $\R$-subgroup $\mathbf P$ has $\mathbf P(\R)\cap G=\Pmin$, and the standard parabolic
$\R$-subgroups give the $P_\Theta$;
\item for a parabolic $\R$-subgroup $\mathbf P$ one has $(\mathbf G/\mathbf P)(\R)=\mathbf G(\R)/\mathbf P(\R)$
(\cite{Bo91}, \S20; \cite{BT65}), so the real points of the flag variety $\mathbf G/\mathbf P$ form a single
$\mathbf G(\R)$-orbit, a flag manifold in our sense.
\end{itemize}
Proposition~\ref{prop:realpoints} is the elementary shadow of the last statement. If $\mathbf Q$ is a
parabolic subgroup of $\mathbf G_\C$ which is not conjugate to one defined over $\R$, the variety
$\mathbf G/\mathbf Q$ may have no real points at all, and its $G$-orbits are not flag manifolds of $G$; the
complex flag manifolds of $\mathbf G_\C$ which are ``defined over $\R$'' are those of the form
$\mathbf G/\mathbf P$ with $\mathbf P$ defined over $\R$. The parabolic subgroups of Definition~\ref{def:flag}
are the real points of parabolic $\R$-subgroups, intersected with $G$. Further aspects are treated
in \cite{BT72}. Our approach replaces the algebraic geometry by the dynamics of linear flows, at the
price of being restricted to $k=\R,\C$.

\subsection{Morse theory and dynamics}\label{sec:dynamicsoutlook}

The height functions $f_X$, $X\in\aaa$, are Morse--Bott functions on every flag manifold, and they are
perfect for $\Z/2$-coefficients, and for all coefficients in the complex case \cite{DKV83}. For
special $X$ the flow $\Phi_X$ is a Morse--Smale gradient flow, and its attractors are exactly the
unions $\bigcup_{x\in U}\bar N\cdot x$ for upper sets $U$ of $(W/W_\Theta,\le)$ \cite{Hi26}. So the lattice of
attractors in the sense of Conley and Robbin--Salamon \cite{RS92} is the lattice of upper sets of
the Bruhat order, and depends only on $(W,W_\Theta)$. For non-generic $X$ the fixed point sets are
flag manifolds of the centralizer $Z_G(X)$, and the theory becomes Morse--Bott. Flows on flag
bundles, i.e.\ linear flows on vector bundles projected to flag bundles, are studied in control
theory and in the theory of Lyapunov exponents; their finest Morse decompositions are
described by San Martin and his collaborators in terms of the Weyl group \cite{BBSM07}.

\subsection{Convexity}\label{sec:convexity}

The height functions are the components of the moment map
\[\mu\colon\cM\to\aaa,\qquad\la\mu([v]),X\ra=\frac{\la Xv\mid v\ra}{\la v\mid v\ra},\]
which, for $\cM=K\cdot x_o$, is Kostant's projection of the orbit $\Ad(K)H_\lambda\subeq\p$ to $\aaa$. Kostant's
convexity theorem \cite{Ko73} states that $\mu(\cM)$ is the convex hull of $W\cdot H_\lambda$, the image of
the set $\cF_\cM$ of fixed points of a special flow. The complex case is a special case of the
convexity theorem of Atiyah \cite{At82} and Guillemin--Sternberg \cite{GS82} for torus actions.
In this way the combinatorics of the Bruhat decomposition and the geometry of the convex
polytope $\mu(\cM)$ are both controlled by the fixed points of special flows.

\subsection{Boundaries and discrete groups}\label{sec:boundaries}

The flag manifold $G/\Pmin$ is the \emph{Furstenberg boundary} of the symmetric space $G/K$, and the
$G/P_\Theta$ are its partial boundaries; they appear in the Satake and Furstenberg compactifications
of $G/K$. In the theory of discrete subgroups of $G$, such as Anosov representations of
hyperbolic groups \cite{Lab06}, \cite{GW12}, \cite{KLP18}, \cite{GGKW17}, one considers equivariant
maps from the boundary of the group to flag manifolds $G/P_\Theta$, and proximal projective
realizations (Corollary~\ref{cor:proximal}, Remark~\ref{rem:GGKW}) reduce many questions to
the case of $\SL(n,\R)$ acting on projective spaces. The dynamics of $A$, or of the Cartan
projection of a sequence in $G$, on flag manifolds is the central tool there. Its simplest
instance is the north--south dynamics of a special flow on a flag manifold.

\subsection{Notes on Section~\ref{ch:outlook}}
For spherical and affine buildings see \cite{AB08} and \cite{Ti74}, and for their role in the
representation theory of $p$-adic groups see \cite{BrT72}. The structure theory of reductive groups
over arbitrary fields is due to Borel and Tits \cite{BT65}, \cite{BT72}; textbook accounts are
\cite{Bo91} and, for algebraically closed fields, \cite{Hu75}. The Morse theory of height functions
on real flag manifolds is developed in \cite{DKV83}, and the attractor lattices of special flows
in \cite{Hi26}. Convexity theorems are due to Kostant \cite{Ko73}, Atiyah \cite{At82} and Guillemin
and Sternberg \cite{GS82}. For flag manifolds in the theory of Anosov representations see
\cite{GW12}, \cite{KLP18} and \cite{GGKW17}.


\end{document}